\documentclass[11pt,a4paper,reqno]{amsart}
\usepackage[T1]{fontenc}
\usepackage[utf8]{inputenc}
\usepackage{lmodern,amsmath,amssymb,mathtools,microtype}
\usepackage[width=15.6cm,height=23.8cm,includehead]{geometry}
\usepackage{enumitem,booktabs}
\usepackage[font=footnotesize,skip=10pt]{caption}
\usepackage[hidelinks]{hyperref}
\hypersetup{pdftitle={A nullity condition on locally conformally almost K\"ahler manifolds},
 pdfauthor={Beniamino Cappelletti-Montano}}
\allowdisplaybreaks[1]
\newtheorem{mainthm}{Theorem}

\newtheorem{theorem}{Theorem}[section]
\newtheorem{proposition}[theorem]{Proposition}
\newtheorem{lemma}[theorem]{Lemma}
\newtheorem{corollary}[theorem]{Corollary}
\theoremstyle{definition}
\newtheorem{definition}[theorem]{Definition}
\newtheorem{example}[theorem]{Example}
\theoremstyle{remark}
\newtheorem{remark}[theorem]{Remark}
\newcommand{\R}{\mathbb R}
\newcommand{\D}{\mathcal D}
\newcommand{\V}{\mathcal V}
\newcommand{\PP}{\mathbb P}
\newcommand{\Ric}{\operatorname{Ric}}

\newcommand{\tr}{\operatorname{tr}}

\newcommand{\Lie}{\mathcal L}
\newcommand{\Span}{\operatorname{span}}
\newcommand{\HH}{\mathbb H}
\newcommand{\Sphere}{\mathbb S}
\newcommand{\nD}{\nabla^{\D}}
\numberwithin{equation}{section}
\setlist[enumerate]{label=\textup{(\roman*)},leftmargin=2.2em,itemsep=3pt,topsep=4pt}
\title[A nullity condition on LCAK manifolds]{A nullity condition on\\ locally
conformally almost K\"ahler manifolds}
\author[B. Cappelletti-Montano]{Beniamino Cappelletti-Montano}
\address{Department of Mathematics and Computer Science, University of Cagliari,
Palazzo delle Scienze, Via Ospedale 72, 09124 Cagliari, Italy}
\email{b.cappellettimontano@unica.it}
\thanks{The author was partially supported by the project ProBiki,
funded by Fondazione di Sardegna, and acknowledges the support from
GeoStat-Lab.}
\date{}
\begin{document}
\begin{abstract}
We study locally conformally almost K\"ahler manifolds with unit Lee form whose
anti-Lee vector field satisfies a $(\kappa,\mu)$-nullity condition.
For $\mu\ne0$ we obtain four local models; in each of them, the Lee and anti-Lee
vector fields span a totally geodesic foliation along whose leaves the almost
complex structure is parallel. When these vector fields commute, the metric splits
locally as a product, with a contact metric factor whenever the anti-Lee vector field
is not parallel, whereas in the noncommuting case it is either a warped product with
arbitrary almost K\"ahler fibre or the locally symmetric product
$\mathbb H^{n+2}(-4)\times\mathbb S^n(1)$. If, in addition, the metric is complete
and has finite volume, then the Lee form is parallel unless the manifold is an Inoue
surface of type $S^0$ with the Tricerri metric. For $\mu=0$, under the same global
hypotheses, the Lee form is parallel if and only if the plane spanned by the Lee and
anti-Lee vector fields is integrable. Finally, when the almost complex structure is
integrable, we classify the local models for all values of $\kappa$ and $\mu$.
\end{abstract}
\maketitle

\section{Introduction}\label{sec:introduction}

A Hermitian metric on a complex manifold is \emph{locally conformally K\"ahler}
\textup{(LCK)} if near each point a conformal change makes it K\"ahler.
Many compact complex surfaces admit such metrics even though they carry no
K\"ahler metric \cite{Belgun2000,VVO2021}. The local conformal factors
determine a closed $1$-form $\theta$, the Lee form.
When $\theta$ is nonzero and parallel, the metric is called \emph{Vaisman} and
its local geometry is governed by Sasakian geometry \cite{OV2024}.
Inoue surfaces admit no Vaisman metric \cite{Belgun2000}, yet on those of
type $S^0$ the metrics of Tricerri have a Lee form of constant length
\cite{Inoue1974,Tricerri1982}. They will reappear in our classification of complete manifolds of finite volume.

If the complex structure is not assumed to be integrable, one obtains
\emph{locally conformally almost K\"ahler} \textup{(LCAK)} manifolds
\cite{Vaisman1976}, the metric side of locally conformally symplectic
geometry. The existence results of Eliashberg and Murphy \cite{EM2023} and
Bertelson and Meigniez \cite{BM2021} show that every closed connected
manifold of real dimension at least $4$ admitting an almost complex
structure and with $b_1>0$ carries a locally conformally symplectic form
with nonexact Lee form. Choosing a compatible almost complex structure
gives an LCAK structure.
Even on compact manifolds, dropping integrability changes the picture.
For instance, a compact pluricanonical LCK manifold with nonzero Lee
form is Vaisman \cite{MMpluri}, whereas a compact pluricanonical
LCAK manifold can have nonparallel Lee form \cite{ADL2026}.
We seek a curvature condition that recovers rigidity in the pluricanonical
case while still allowing examples such as the metrics of Tricerri.

Contact metric geometry suggests such a condition. The
$(\kappa,\mu)$-nullity condition, introduced by Blair, Koufogiorgos and Papantoniou in \cite{BKP1995},
prescribes the curvature in the direction of the Reeb vector field. It includes the
Sasakian manifolds and the unit tangent bundles of spaces of constant
curvature \cite{BKP1995}, and its non-Sasakian solutions are completely
classified \cite{Boeckx1999,Boeckx2000}. An LCAK manifold also has a
distinguished direction, that of the anti-Lee vector field, which is the image under
the almost complex structure of the vector field dual to $\theta$. On a
Vaisman manifold it coincides, up to a scale factor, with the Reeb vector field of the underlying
Sasakian structure.  A natural choice is therefore to impose a nullity condition on the
anti-Lee vector field of an LCAK manifold, with no assumption on the covariant derivative of $\theta$.

For $\mu\ne0$ and a Lee form of nonzero constant length, the local
classification splits according to whether the Lee and anti-Lee vector fields
commute, yielding two local models in each branch; only one of the four has
parallel Lee form, while in the locally symmetric case
$\HH^{n+2}(-4)\times\Sphere^n(1)$ both the metric and $J$ are uniquely
determined up to local isomorphism.
Completeness and finite volume impose a further restriction. If the Lee
form is not parallel, the manifold must be an Inoue surface of type $S^0$
with the Tricerri metric. In particular, compactness, real dimension $4$
and integrability of $J$ all follow from the hypotheses.
In the
pluricanonical case, the nullity condition already implies locally that
$\theta$ is parallel, and this holds for $\mu=0$ as well.

To make this precise, recall that an almost Hermitian manifold
$(M^{2n+2},J,g)$, $n\ge1$, with fundamental form $\Omega=g(\cdot,J\cdot)$, is
LCAK if there is a $1$-form $\theta$, the Lee form, such that
\begin{equation}\label{eq:setting}
 d\Omega=\theta\wedge\Omega,\qquad d\theta=0 .
\end{equation}
Locally one can then write $\theta=df$, and the conformal metric $e^{-f}g$ is
almost K\"ahler \cite{Vaisman1976,Vaisman1985}. We consider Lee forms of
nonzero constant length, as for Vaisman manifolds and for the metrics of
Tricerri on the surfaces of type $S^0$, and after a homothety we assume that
$|\theta|=1$ throughout the paper. Let $B=\theta^\sharp$ be the Lee vector field and
$A=JB$ the anti-Lee vector field, and put
\[
 \alpha=A^\flat,\qquad h=\Lie_AJ,\qquad \D=\Span\{A,B\}^{\perp}.
\]
The vector field $B$ is geodesic, while $A$ preserves $\Omega$, so that $h$ vanishes
precisely when $A$ is Killing.  If $\PP$ denotes the orthogonal
projection onto $\D$, the nullity condition reads
\begin{equation}\label{eq:nullity}
 R(X,Y)A=\kappa\big(\alpha(Y)\PP X-\alpha(X)\PP Y\big)
       +\mu\big(\alpha(Y)hX-\alpha(X)hY\big)
\end{equation}
for all $X,Y\in\Gamma(TM)$, where $\kappa$ and $\mu$ are real constants.  On the product of a contact metric manifold with
a line \eqref{eq:nullity} is exactly the contact nullity equation of the
first factor, after the rescaling in Theorem~\ref{thm:contact}.

Our first result describes all solutions of \eqref{eq:nullity} with $\mu\ne0$ up to local
isomorphism, that is, up to local isometries preserving $J$ and $\theta$.
The contact metric structures that appear in it are normalized by
$d\widehat\eta=2\widehat g(\cdot,\varphi\cdot)$, with
$\widehat h=\frac12\Lie_\xi\varphi$, and in every model one has $\theta=dt$,
$B=\partial_t$, $JB=A$ and $JA=-B$.

\begin{mainthm}\label{thm:A}
Let $M$ be a connected LCAK manifold with unit Lee form satisfying
\eqref{eq:nullity} with $\mu\ne0$. Then the characteristic plane
$\V=\Span\{A,B\}$ is integrable with totally geodesic leaves,
$\nabla_AJ=\nabla_BJ=0$, and $[A,B]=-cA$ with $c=0$ or $c=\mu$. Moreover, exactly one of the following models occurs locally.
\begin{enumerate}
\item \emph{Parallel Lee form. } The metric is $dt^2+4\widehat g$,
where $(C^{2n+1},\varphi,\xi,\widehat\eta,\widehat g)$ is a contact
metric $(4\kappa,4\mu)$-space. Here $A=\xi/2$ and $J=\varphi$
on $\ker\widehat\eta$.
\item \emph{Commuting fields and nonparallel Lee form. }
One has $\kappa=0$ and, for $m+\ell=n$, $\ell>0$,
\[
 g=4\widehat g+dt^2+e^t g_{N,t},\qquad
 g_{N,t}=-\omega_N(\cdot,J_t\cdot).
\]
For $m\ge1$ the first factor is a contact metric $(0,4\mu)$-space
of dimension $2m+1$, with $A=\xi/2$ and $J|_{\ker\widehat\eta}=\varphi$
as in \textup{(i)}. For $m=0$ replace $4\widehat g$ by $ds^2$ and put
$A=\partial_s$. On the symplectic manifold
$(N^{2\ell},\omega_N)$ one has $J|_{TN}=J_t$, where $J_t$ is any smooth
family of almost complex structures for which
$-\omega_N(\cdot,J_t\cdot)$ is a Riemannian metric.
\item \emph{Warped metric. } One has $c=\mu=2\kappa\ne0$ and
\begin{equation}\label{eq:warpmetric}
 g=dt^2+e^{-2ct}ds^2+e^t g_N,\qquad
 A=e^{ct}\partial_s,\qquad J|_{TN}=J_N,
\end{equation}
where $(N^{2n},J_N,g_N)$ is an arbitrary almost K\"ahler manifold.
\item \emph{Locally symmetric product. } One has $c=\kappa=\mu=-2$.
$M$ is locally a Riemannian product $\HH^{n+2}(-4)\times\Sphere^n(1)$, with the
almost complex structure of \eqref{eq:productJ}.
\end{enumerate}
\end{mainthm}

In particular, the Lee and anti-Lee vector fields can fail to commute only on the line
$\mu=2\kappa$ and at the isolated point $\kappa=\mu=-2$ of the parameter
plane. The parameters themselves are not always determined by the structure.
When $h=0$, that is, in \textup{(i)} with $\kappa=1/4$ and in \textup{(ii)}
with $m=0$, equation \eqref{eq:nullity} holds for every $\mu$.

In \textup{(i)} the contact factor is locally determined by the parameters and
the dimension if $\kappa<1/4$ \cite{Boeckx1999,Boeckx2000}, whereas for
$\kappa=1/4$ it is an arbitrary Sasakian manifold. In \textup{(ii)} the metric can vary with $t$ on the kernel of
$h|_\D$. In \textup{(iii)} the freedom lies in the fibre, whose curvature
enters the ambient Ricci tensor even though $h|_\D=0$. By contrast, both the
metric and the almost complex structure of \textup{(iv)} are locally
determined.

The local models also determine how the endomorphism $H=h|_\D$ varies.
For the projected connection $\nD=\PP\nabla$ we have $\nD_XH=0$ whenever
$X\in\D$. In particular, the eigendistributions of $H$ with nonzero
eigenvalue are involutive (Corollary~\ref{cor:eigen}).
Theorem~\ref{thm:derivative} gives the full formulas for $\nabla h$
and $\Lie_Ah$. Among the four models, precisely the warped metrics
in \textup{(iii)} with $c=-1/2$ and Ricci-flat fibre are Einstein
(Corollary~\ref{cor:einstein}).

Theorem~\ref{thm:A} is a local statement. On complete manifolds of finite
volume the possibilities are much more restricted. To describe them we need
the counterpart of the Vaisman condition for almost complex structures.
Following
Addison, Dr\u{a}ghici and Lejmi \cite{ADL2026}, an LCAK structure is called
\emph{pluricanonical} if $\nabla\theta$ is $J$-anti-invariant and the image of
the Nijenhuis tensor of $J$ is orthogonal to $\V$. When $|\theta|=1$ this
amounts to the single equation $\Omega=d\alpha+\alpha\wedge\theta$
(Proposition~\ref{prop:pluriselfcontained}). A pluricanonical structure with
parallel Lee form will be called \emph{almost Vaisman}, since for integrable
$J$ it is a Vaisman structure in the usual sense.

\begin{mainthm}\label{thm:B}
Let $M$ be a connected LCAK manifold with unit Lee form satisfying
\eqref{eq:nullity}. Assume that $g$ is complete and has finite volume.
\begin{enumerate}
\item For $\mu\ne0$, either $M$ is almost Vaisman or it is a compact
Inoue surface of type $S^0$ with the structure induced by
\eqref{eq:warpmetric} for $c=1$ and flat fibre. In the latter case
$(\kappa,\mu)=(1/2,1)$. Every such Inoue surface admits this structure.
\item For $\mu=0$, integrability of $\V$, parallelism of $\theta$ and
pluricanonicity are equivalent.
\end{enumerate}
\end{mainthm}

In part \textup{(i)}, finite volume forces the divergence of the Lee field to
vanish. If the Lee form is not parallel, this leaves only the warped metrics
\eqref{eq:warpmetric} with $c=n$. An arithmetic argument on the deck group then
gives $n=1$, and one is left with the metrics of Tricerri. A similar
obstruction was found by Andrada and Origlia \cite{AO2018} for lattices in
almost abelian Lie groups with invariant LCK structures. Here no group
structure is assumed, since we start from the curvature equation and allow
arbitrary deck transformations preserving the lifted structure, with finite
volume in place of compactness. The argument also yields the possible ranks of
the kernel of the period homomorphism of the Lee form, for all complete warped
metrics with $c\ne0$ and nonexact Lee form (Theorem~\ref{thm:periods}).

Some of our results are purely local and hold for all values of the
parameters, including $\mu=0$. The parallelism of the Lee form in the
pluricanonical case, already mentioned, is proved in
Theorem~\ref{thm:pluri_rigid}. In fact the weaker condition
$d\alpha|_{\ker\theta}=\Omega|_{\ker\theta}$ is enough to force the structure
to be almost Vaisman. Moreover, almost Vaisman $(\kappa,\mu)$-spaces are preserved, up to a change
of the parameters, by the $\Sigma$-homotheties, the analogue of the $D$-homothetic deformations of
contact metric geometry (Theorem~\ref{thm:levels}). When
$J$ is integrable we obtain a complete list of the solutions, which are either
Vaisman or of the form \eqref{eq:warpmetric} with K\"ahler fibre, where $c=0$
is allowed if $\kappa=0$ (Theorem~\ref{thm:LCK_classification}).

For $\mu=0$ the tensor $h$ disappears from \eqref{eq:nullity}, and when $J$ is not
integrable the plane $\V$ can fail to be integrable even if the Lee form is parallel.
We show this by a complete example of infinite volume
(Theorem~\ref{td:thm:hyperbolic}).

\section{LCAK manifolds with unit Lee form}\label{sec:general}

\subsection{Conventions and setting}
All manifolds and tensor fields are smooth, and manifolds are connected and
without boundary. 
For $1$-forms $\beta,\gamma$ we use the conventions
\[
 d\beta(X,Y)=X(\beta(Y))-Y(\beta(X))-\beta([X,Y]),\quad
 (\beta\wedge\gamma)(X,Y)=\beta(X)\gamma(Y)-\beta(Y)\gamma(X),
\]
without the factor $\frac12$ that appears in the definition of $d\beta$ in
\cite{Blair2010}. We write $\nabla$ for the Levi-Civita connection and use
an asterisk for the metric adjoint. 

The object of this paper is an LCAK manifold $(M^{2n+2},J,g)$, $n\ge1$, whose
Lee form has constant length $|\theta|=1$ and whose anti-Lee vector field satisfies the
nullity condition \eqref{eq:nullity} for some constants $\kappa,\mu\in\R$. We
call it an \emph{LCAK $(\kappa,\mu)$-space}. Many
of the identities that we need do not depend on \eqref{eq:nullity}. For this
reason, in this section $M$ is any LCAK manifold with $|\theta|=1$, and
\eqref{eq:nullity} is assumed only where it is explicitly mentioned. The
condition $|\theta|=1$ will be assumed throughout the paper and will not be repeated.

We keep the notation of the Introduction. Thus $B=\theta^\sharp$ is the Lee vector
field, $A=JB$ is the anti-Lee vector field, $\alpha=A^\flat$, $h=\Lie_AJ$ and
$\D=\Span\{A,B\}^\perp$. Since $g(JB,X)=-g(B,JX)$, we have
$\alpha=-\theta\circ J$, and the ortogonal projection onto $\D$ is
\[
 \PP X=X-\alpha(X)A-\theta(X)B .
\]
The covariant derivatives of the Lee and anti-Lee vector fields are denoted by
\[
 SX=\nabla_XB,\qquad TX=\nabla_XA.
\]
In general $h$ does not preserve the distribution $\D$. Thus we define
\begin{equation*}
    H=\PP h|_\D .
\end{equation*}
We will prove that if \eqref{eq:nullity} holds with $\mu\ne0$, then $h$ preserves $\D$ and
$H=h|_\D$, by \eqref{eq:c} below.

\begin{lemma}\label{lem:basic}
For an LCAK manifold, the following properties hold.
\begin{enumerate}
\item The endomorphism $S$ is self-adjoint and $SB=0$. In particular $B$ is
geodesic.
\item We have $\iota_A\Omega=\theta$, $\iota_B\Omega=-\alpha$ and
\begin{equation}\label{eq:LBomega}
 \Lie_A\Omega=0,\qquad
 \Lie_B\Omega=\Omega-d\alpha-\alpha\wedge\theta .
\end{equation}
In particular the flow of $A$ preserves the Riemannian volume.
\item The tensor $h$ satisfies
\begin{equation}\label{eq:basicH}
 hJ=-Jh,\qquad h^*=h,\qquad \tr h=0,\qquad
 (\Lie_Ag)(X,Y)=-g(X,JhY).
\end{equation}
In particular $h=0$ if and only if $A$ is a Killing vector field.
\item We have $hA=-[A,B]$ and $hB=-J[A,B]$.
\end{enumerate}
\end{lemma}
\begin{proof}
Since $d\theta=0$, $S$ is self-adjoint. From $g(SX,B)=\frac12X(|B|^2)=0$ we then
get $SB=0$. The two contractions in (ii) follow from $JB=A$ and $JA=-B$, and
Cartan's formula gives
\[
 \Lie_A\Omega=d\theta+\iota_A(\theta\wedge\Omega)=0,\qquad
 \Lie_B\Omega=-d\alpha+\iota_B(\theta\wedge\Omega)
 =-d\alpha+\Omega+\theta\wedge\alpha .
\]
As the volume form is
$\Omega^{n+1}/(n+1)!$ up to sign, by
the first formula in \eqref{eq:LBomega} we get that
the flow of $A$ preserves the volume. Taking the Lie derivative along $A$ of
$J^2=-I$ and of $\Omega=g(\cdot,J\cdot)$, we obtain the first and the last
identity in \eqref{eq:basicH}. The last one shows that $Jh$ is self-adjoint, and
since $h$ anticommutes with $J$, it is self-adjoint and trace-free. Finally, (iv)
is the definition of $h$ applied to $A$ and $B$.
\end{proof}

Locally $\theta=df$, and the metric $e^{-f}g$ is almost K\"ahler. Its
Levi-Civita connection depends only on $g$ and $\theta$. It is the Weyl
connection, given by
\[
 \mathsf{D}_XY=\nabla_XY-\tfrac12\bigl(\theta(X)Y+\theta(Y)X-g(X,Y)B\bigr),
\]
and it is defined on the whole of $M$. We put $Q=\mathsf{D}J$ and
$Q_XY=(\mathsf{D}_XJ)Y$. This tensor vanishes exactly when the metrics $e^{-f}g$
are K\"ahler. A special role is played by the endomorphism
\[
 \widehat QX=Q_XB .
\]

\begin{lemma}\label{lem:intrinsic}
The following properties hold.
\begin{enumerate}
\item For all $X,Y\in\Gamma(TM)$
\begin{equation}\label{eq:nablaJsplit}
 (\nabla_XJ)Y=\tfrac12\bigl(g(X,Y)A-\alpha(Y)X+g(JX,Y)B-\theta(Y)JX\bigr)
 +Q_XY .
\end{equation}
\item Each $Q_X$ is skew-adjoint and anticommutes with $J$. Moreover
\begin{equation}\label{eq:Qcyclic}
 g(Q_XY,Z)+g(Q_YZ,X)+g(Q_ZX,Y)=0,\qquad Q_{JX}=Q_XJ,
\end{equation}
and $N_J(X,Y)=2J(Q_YX-Q_XY)$. In particular $J$ is integrable if and only if
$Q=0$.
\item The endomorphism $\widehat Q$ takes values in $\D$ and anticommutes with
$J$. Moreover $Q_XA=-J\widehat QX$, $Q_B=-Q_AJ$ and
\begin{equation}\label{eq:THgeneral}
 T=-\tfrac12J\PP+JS+\widehat Q,\qquad
 h=Q_A-(S+JSJ)+2J\widehat Q,\qquad
 \nabla_BA=(\nabla_BJ)B=\widehat QB .
\end{equation}
\end{enumerate}
\end{lemma}
\begin{proof}
Let $L_XY$ be the first term on the right-hand side of \eqref{eq:nablaJsplit}.
The definition of $\mathsf{D}$ gives $(\mathsf{D}_XJ)Y=(\nabla_XJ)Y-L_XY$, which
is (i). Next, 
since $\mathsf{D}$ is the Levi-Civita connection of the almost K\"ahler metrics
$e^{-f}g$, each $Q_X$ is skew-adjoint and anticommutes with $J$. The cyclic
identity in \eqref{eq:Qcyclic} expresses the closedness of their fundamental
forms. The second identity in \eqref{eq:Qcyclic} is equivalent to
$(\mathsf{D}_XJ)Y+(\mathsf{D}_{JX}J)JY=0$, which holds for every almost K\"ahler
metric \cite{GrayHervella1980}. As $\nabla$ is torsion-free, the Nijenhuis tensor of $J$ is given by
\[
 N_J(X,Y)=(\nabla_{JX}J)Y-(\nabla_{JY}J)X+J(\nabla_YJ)X-J(\nabla_XJ)Y .
\]
The term $L$ does not contribute to this expression, and the properties of $Q$
give $N_J(X,Y)=2J(Q_YX-Q_XY)$. If $N_J=0$, then $g(Q_XY,Z)$ is symmetric in $X,Y$
and skew-symmetric in $Y,Z$, hence it is zero. This proves (ii). Moreover, 
we have $g(Q_XB,B)=0$ and $g(Q_XB,A)=g(Q_XA,B)=-g(Q_XB,A)$, so $\widehat Q$ takes
values in $\D$. The other algebraic properties in (iii) follow from
$Q_{JX}=Q_XJ$ and $B=-JA$. Finally $L_A=L_B=0$ and $L_XB=-\frac12J\PP X$. Hence
$\nabla_XA=(\nabla_XJ)B+J\nabla_XB$ gives the formula for $T$ and, for $X=B$, the
one for $\nabla_BA$ in \eqref{eq:THgeneral}. The formula for $h$ follows from
$hX=(\nabla_AJ)X-T(JX)+JTX$.
\end{proof}

\subsection{Pluricanonical structures}
\begin{definition}\label{def:pluri}
An LCAK structure on $M$ is \emph{pluricanonical} if, for all $X,Y\in\Gamma(TM)$,
\begin{equation}\label{eq:pluridef}
 (\nabla\theta)(JX,JY)=-(\nabla\theta)(X,Y),\qquad
 \theta(N_J(X,Y))=\alpha(N_J(X,Y))=0 .
\end{equation}
It is \emph{almost Vaisman} if, in addition, $\nabla\theta=0$.
\end{definition}

If $J$ is integrable, the almost Vaisman structures are the usual Vaisman
structures. We use Definition~11 of \cite{ADL2026}. With our signs, the fundamental form
in that paper is $-\Omega$ and $J\theta$ is our $\alpha$.
For the unit Lee form considered here, the next proposition gives a direct
proof of the characterization in \cite[Theorem~14]{ADL2026} and records the
identities we shall need.

\begin{proposition}\label{prop:pluriselfcontained}
The following conditions are equivalent.
\begin{enumerate}
\item The structure is pluricanonical.
\item $SJ=-JS$, and $\widehat Q$ is self-adjoint.
\item The fundamental form is given by
\begin{equation}\label{eq:pluriform}
 \Omega=d\alpha+\alpha\wedge\theta .
\end{equation}
\end{enumerate}
If they hold, then
\begin{gather}
 \nabla_AA=\nabla_AB=\nabla_BA=\nabla_BB=0,\qquad
 \nabla_AJ=\nabla_BJ=0,\qquad hA=hB=0,\label{eq:pluribasic}\\
 T=-\tfrac12J(\PP+h).\label{eq:pluriT}
\end{gather}
\end{proposition}
\begin{proof}
The first condition in \eqref{eq:pluridef} means $JSJ=S$, that is $SJ=-JS$. By
Lemma~\ref{lem:intrinsic}, $\theta(N_J(X,Y))=-2\alpha(Q_YX-Q_XY)$ and
$\alpha(Q_XY)=-g(Q_XA,Y)=g(J\widehat QX,Y)$. Since $\widehat Q^*$ also
anticommutes with $J$, we get
\[
 \theta\bigl(N_J(X,Y)\bigr)=2g\bigl(J(\widehat Q-\widehat Q^*)X,Y\bigr),
\]
while $\alpha(N_J(X,Y))=\theta(N_J(JX,Y))$. Hence (i) and (ii) are equivalent.
Next, from $d\alpha(X,Y)=g((T-T^*)X,Y)$ and \eqref{eq:THgeneral} it follows that
\[
 T-T^*=-J\PP+(JS+SJ)+(\widehat Q-\widehat Q^*),
\]
while $(\Omega-\alpha\wedge\theta)(X,Y)=-g(J\PP X,Y)$. Thus (iii) means that
$(JS+SJ)+(\widehat Q-\widehat Q^*)=0$. The first summand commutes with $J$ and the
second anticommutes with $J$, so both vanish and we obtain (ii). As for the last statement, assume now (ii). Then $SA=SJB=-JSB=0$. As $\widehat Q$ is self-adjoint with
values in $\D$, we have $\widehat QA=\widehat QB=0$. If $X,Y\in\Gamma(\D)$, the cyclic
identity \eqref{eq:Qcyclic} for $(X,Y,B)$ gives
$g(Q_BX,Y)=g((\widehat Q-\widehat Q^*)X,Y)=0$. Since also $Q_BB=\widehat QB=0$ and
$Q_BA=-J\widehat QB=0$, we obtain $Q_B=0$ and $Q_A=Q_BJ=0$. The first term on the
right-hand side of \eqref{eq:nablaJsplit} vanishes for $X=A$ and $X=B$, so that
$\nabla_AJ=\nabla_BJ=0$. By \eqref{eq:THgeneral}, $\nabla_AA=\nabla_BA=0$ and
$h=-2S+2J\widehat Q$. The remaining identities follow.
\end{proof}

\begin{theorem}\label{thm:pluri_rigid}
A pluricanonical LCAK manifold with unit Lee form is almost Vaisman if and only if $R(X,B)A=0$
for every $X\in\Gamma(\D)$. In particular, every pluricanonical LCAK $(\kappa,\mu)$-space is
almost Vaisman.
\end{theorem}
\begin{proof}
If $B$ is parallel, then $R(X,B)=0$ for every $X$. Conversely, suppose that $R(X,B)A=0$ for every
$X\in\Gamma(\D)$. We use the identities of Proposition~\ref{prop:pluriselfcontained}. Since
$\nabla_B$ preserves $\D$, all the computations take place on $\D$. As $\nabla_BA=0$, we have
$0=R(X,B)A=-(\nabla_BT)X-TSX$, and by \eqref{eq:pluriT}
\[
 \nabla_Bh=-(I+h)S .
\]
Both $S$ and $\nabla_Bh$ anticommute with $J$, whereas $hS$ commutes with $J$. Therefore $hS=0$
and $\nabla_Bh=-S$. Since $h$ and $S$ are self-adjoint, we also have $Sh=0$. If we differentiate
$hS=0$ along $B$, we obtain $h\nabla_BS=S^2$, and hence $S^3=Sh\nabla_BS=0$. As $S$ is
self-adjoint, it follows that $S=0$, that is, the Lee form is parallel.
Finally, let \eqref{eq:nullity} hold. Since $\alpha(B)=0$, $\PP B=0$ and, by
\eqref{eq:pluribasic}, $hB=0$, we have $R(X,B)A=0$ for every $X$.
\end{proof}

\begin{remark}\label{rem:sharp}
The proof of Theorem~\ref{thm:pluri_rigid} uses only the mixed curvature
equation $R(X,B)A=0$ for $X\in\D$. The equation obtained by setting $Y=A$
does not suffice. Indeed, in the two examples of
\cite[Section~4.1, \textup{(ii)} and \textup{(iii)}]{ADL2026} with
nonparallel Lee form, $A=e_1$ is central. Thus $h=0$ and
$T=-\tfrac12J\PP$ by \eqref{eq:pluriT}. Since $TA=0$ and $\nabla_AT=0$
by \eqref{eq:pluribasic}, we obtain
$R(X,A)A=-T^2X=\tfrac14\PP X$.
Both examples admit compact quotients.
\end{remark}

\begin{proposition}\label{prop:parallelpluri}
Let $M$ be an LCAK manifold with parallel Lee form. Then $M$ is pluricanonical,
and hence almost Vaisman, if and only if $[A,B]=0$. This condition is always
satisfied if $M$ is an LCAK $(\kappa,\mu)$-space with $\mu\ne0$.
\end{proposition}
\begin{proof}
If $M$ is pluricanonical, then $[A,B]=0$ by \eqref{eq:pluribasic}. Conversely, let $[A,B]=0$, and put
\[
 \Phi:=\Lie_B\Omega=\Omega-d\alpha-\alpha\wedge\theta ,
\]
where the second equality comes from \eqref{eq:LBomega}. By
Proposition~\ref{prop:pluriselfcontained} we have to show that $\Phi=0$.
Since $B$ is parallel and commutes with $A$, we have $\Lie_Bg=0$ and
$\Lie_B\alpha=\Lie_B\theta=0$, so that $\Lie_B\Phi=\Lie_B\Omega=\Phi$. As $|\Omega|$ is constant and $B$ is Killing,
\[
0=\tfrac12B(|\Omega|^2)=\langle\Omega,\Phi\rangle,\qquad
0=B\langle\Omega,\Phi\rangle=|\Phi|^2+\langle\Omega,\Phi\rangle=|\Phi|^2 .
\]
Hence $\Phi=0$.

Let now \eqref{eq:nullity} hold with $\mu\ne0$ and let $B$ be parallel. Setting
$Y=A$ in \eqref{eq:nullity} and taking the scalar product with $A$, we get
$g(hX,A)=\alpha(X)g(hA,A)$ for every $X$, that is, $hA$ is proportional to $A$. But $hA=-[A,B]=\nabla_BA$ is orthogonal to $A$, so
$[A,B]=0$. 
\end{proof}

Combining Theorem~\ref{thm:pluri_rigid} with Proposition~\ref{prop:parallelpluri}, we have the following corollary.

\begin{corollary}
An
LCAK $(\kappa,\mu)$-space with $\mu\ne0$ is pluricanonical if and only if its Lee
form is parallel.
\end{corollary}

\subsection{Relation with contact metric geometry}
Recall that a contact metric structure $(\varphi,\xi,\widehat\eta,\widehat g)$ is given by a (1,1)-tensor field $\varphi$, a contact form $\widehat\eta$ together with the corresponding Reeb vector field $\xi$, and a Riemannian metric $\widehat g$ such that
\[
 \varphi^2=-I+\widehat\eta\otimes\xi,\quad
 \widehat\eta(\xi)=1,\quad
 \widehat g(\varphi X,\varphi Y)=\widehat g(X,Y)-\widehat\eta(X)\widehat\eta(Y),
\]
\begin{equation}\label{eq:contactconvention}
 d\widehat\eta(X,Y)=2\widehat g(X,\varphi Y)
\end{equation}
hold.
The factor $2$ in \eqref{eq:contactconvention} is due only to our normalization of
the exterior derivative, and the structure is the usual one of
\cite{Blair2010,BKP1995}. In particular, the (1,1)-tensor field $\widehat h=\tfrac12\Lie_\xi\varphi$ satisfies
$\widehat\nabla_X\xi=-\varphi(X+\widehat hX)$. A contact metric manifold is a contact metric
$(\widehat\kappa,\widehat\mu)$-space if
\[
 \widehat R(X,Y)\xi=\widehat\kappa(\widehat\eta(Y)X-\widehat\eta(X)Y)
 +\widehat\mu(\widehat\eta(Y)\widehat hX-\widehat\eta(X)\widehat hY),
\]
and it is Sasakian exactly when $\widehat\kappa=1$ (see \cite{BKP1995}).

\begin{theorem}\label{thm:contact}
Let $(M,J,g)$ be an almost Vaisman manifold. Then $M$ is locally a Riemannian
product $N\times I$, where $N$ is an open subset of a leaf of $\ker\theta$ and
$I\subset\R$ is an interval with coordinate $t$, so that $B=\partial_t$ and
$g=g_N+dt^2$. Moreover, $J$ is invariant under the flow of $\partial_t$. On $N$
the tensors
\begin{equation}\label{eq:contactscale}
 \varphi=J\PP|_{TN},\qquad\xi=2A,\qquad
 \widehat\eta=\tfrac12\alpha|_{TN},\qquad
 \widehat g=\tfrac14g_N
\end{equation}
define a contact metric structure with $\widehat h=h|_{TN}$. The product $N\times I$ satisfies \eqref{eq:nullity} if and only if $N$ is a
contact metric $(4\kappa,4\mu)$-space.
Conversely, any contact metric $(\widehat\kappa,\widehat\mu)$-space $N$ gives an
almost Vaisman structure on $N\times\R$, or on $N\times\Sphere^1$, by
\begin{equation}\label{eq:contactproduct}
 g=4\widehat g+dt^2,\quad B=\partial_t,\quad A=\xi/2,
 \quad J|_{\ker\widehat\eta}=\varphi,\quad JB=A,\quad JA=-B.
\end{equation}
Its Lee form is $dt$, and it satisfies \eqref{eq:nullity} with
$(\kappa,\mu)=(\widehat\kappa/4,\widehat\mu/4)$.
\end{theorem}
\begin{proof}
Since $B$ is parallel, $M$ is locally the metric product of a leaf $N$ of
$\ker\theta$ and a line. By \eqref{eq:pluriform} and \eqref{eq:LBomega} we have $\Lie_B\Omega=0$. Since
also $\Lie_Bg=0$, it follows that $\Lie_BJ=0$. Hence $A=JB$, $\alpha$ and
$h=\Lie_AJ$ are invariant under the flow of $B$ as well. The algebraic identities of a contact metric
structure follow from \eqref{eq:contactscale}, and on $N$
\[
 \widehat g(X,\varphi Y)=\tfrac14\Omega(X,Y)
 =\tfrac14d\alpha(X,Y)=\tfrac12d\widehat\eta(X,Y).
\]
Moreover $\Lie_A\PP=0$, whence $\widehat h=\frac12\Lie_{2A}(J\PP)=h$ on $TN$.
The leaves of $\ker\theta$ are totally geodesic, and a constant rescaling of the
metric does not change the curvature as a $(1,3)$-tensor. Multiplying
\eqref{eq:nullity} by $2$ and using $\alpha=2\widehat\eta$ on $TN$ we get
$\widehat\kappa=4\kappa$ and $\widehat\mu=4\mu$. If $X$ or $Y$ is equal to $B$, both
sides of \eqref{eq:nullity} vanish. This proves the equivalence.
For \eqref{eq:contactproduct} one has $\alpha=2\widehat\eta$ and
$\Omega=d\alpha+\alpha\wedge dt$. The Lee form $dt$ is parallel, so the structure is
almost Vaisman, and the same calculation gives its nullity condition.
\end{proof}

By the normality criterion for a product almost complex structure
\cite{Blair2010}, an almost Vaisman manifold is Vaisman if and only if its
contact factor $N$ is Sasakian. If \eqref{eq:nullity} holds, this happens exactly
when $\kappa=1/4$.

\section{The characteristic foliation and its structure equations}\label{sec:system}

From now until Section~\ref{sec:consequences}, $M$ is an LCAK $(\kappa,\mu)$-space with
$\mu\ne0$. In contact metric geometry the covariant derivative of the Reeb vector field is
known from the beginning, whereas here $\nabla A$ and $\nabla B$ have to be deduced from
the nullity condition. In this section we describe them by means of a function $c$, a
vector field $p$ and two endomorphisms $E$ and $K$ of $\D$, and we write the equations that
these satisfy. In Section~\ref{sec:vanish} we prove that $p=0$ and that $J$ is parallel in
the directions of $A$ and $B$. In Section~\ref{sec:operators} we prove that $c$ is constant
and we find all the possible $E$, $H$ and $K$. The corresponding manifolds are described in
Section~\ref{sec:models}, which completes the proof of Theorem~\ref{thm:A}.

We denote by $\nD$ the metric connection on
$\D$ defined by $\nD_XY=\PP\nabla_XY$, for all $X\in\Gamma(TM)$ and $Y\in\Gamma(\D)$, and
also the connection that it induces on the endomorphisms of $\D$. When convenient, we
write $\langle X,Y\rangle$ for $g(X,Y)$.

Setting $Y=A$ in \eqref{eq:nullity} we get
\[
 R(X,A)A=\kappa\PP X+\mu\bigl(hX-\alpha(X)hA\bigr).
\]
Both $R(X,A)A$ and $\PP X$ are orthogonal to $A$. Since $\mu\ne0$, it follows
that $g( hX,A)=\alpha(X)g(hA,A)$ for every $X$. As $h$ is self-adjoint, this means that
$hA=cA$ with $c=g(hA,A)$. By Lemma~\ref{lem:basic} we conclude that
\begin{equation}\label{eq:c}
 hA=cA,\qquad hB=-cB,\qquad [A,B]=-cA.
\end{equation}
In particular $H=h|_\D$, and $\V=\Span\{A,B\}$ is integrable and is tangent to a foliation, which we
call the \emph{characteristic foliation} and still denote by $\V$. Its normal
bundle is $\D$. For this reason we call \emph{transverse} the vectors and the
endomorphisms of $\D$, and we call $\PP X$ the transverse component of a vector
$X$.
We put
\[
 p=\nabla_BA,\qquad E=\PP S|_\D,\qquad K=\PP T|_\D .
\]
We have $p\in\D$, since $|A|=1$ and $B$ is geodesic. Setting $Y=A$ in the last
identity of \eqref{eq:basicH} and using $hA=cA$, we get, for any $X\in\Gamma(TM)$,
\[
 g(X,\nabla_AA)=(\Lie_Ag)(X,A)=-g( X,JhA)
 =c g( X,B),
\]
that is, $\nabla_AA=cB$. Moreover $\nabla_AB=\nabla_BA+[A,B]=p-cA$. Since $S$ is
self-adjoint and $g( TX,B)=-g( SX,A)$, we obtain, for any $X\in\Gamma(\D)$,
\begin{equation}\label{eq:charconn}
\begin{array}{lll}
 \nabla_AA=cB,&\nabla_AB=p-cA,& SX=EX+g(p,X)A,\\
 \nabla_BA=p,&\nabla_BB=0,& TX=KX-g(p,X)B.
\end{array}
\end{equation}
Moreover $E^*=E$, and the last identity of \eqref{eq:basicH} on $\D$ gives
\begin{equation}\label{eq:Ksym}
 K+K^*=-JH .
\end{equation}
Thus $\nabla A$ and $\nabla B$ are determined by $c$, $p$, $E$ and $K$.

Let $\mathrm{II}(X,Y)=\PP\nabla_XY$, for $X,Y$ tangent to $\V$, be the second
fundamental form of the leaves of $\V$. By \eqref{eq:charconn},
\[
 \mathrm{II}(A,A)=\mathrm{II}(B,B)=0,\qquad \mathrm{II}(A,B)=p .
\]
Hence the leaves of $\V$ are minimal, and they are totally geodesic if and only if $p=0$.

Recall that the curvature tensor satisfies
\begin{equation}\label{eq:pairsym}
 g( R(X,Y)Z,W)=g( R(Z,W)X,Y) .
\end{equation}
Combining \eqref{eq:nullity} with \eqref{eq:pairsym} we have
\begin{equation}\label{eq:RYA}
 R(Y,A)U=-g(\kappa\PP Y+\mu hY,U)A
\end{equation}
for any vector fields $Y,U$ orthogonal to $A$.
In particular $R(X,A)B=R(X,B)A=0$ for $X\in\Gamma(\D)$.

We also consider the endomorphism $G$ of $\D$ defined by
\begin{equation}\label{eq:defG}
 G=\kappa I+\mu H-cE .
\end{equation}
As, by \eqref{eq:nullity}, $R(X,A)A=(\kappa I+\mu H)X$ for $X\in\Gamma(\D)$, we have
$GX=R(X,A)A-cEX$. Finally, $\nD p$ denotes the endomorphism $X\mapsto\nD_Xp$ of $\D$, and
we put $w=|p|^2$ and $P=p^\flat\otimes p$. These are needed only until we prove that $p=0$.

\begin{lemma}\label{lem:riccati}
The following identities hold:
\begin{align}
 \nD_Ap&=0,\quad \nD_Bp=2cp,\quad
 B(c)=c^2-\mu c-w,\quad B(w)=4cw, \label{eq:p}\\
 X(c)&=-2 g(KX,p) \ \textrm{ for any }X\in\Gamma(\D),\label{eq:dc}\\
 \nD_AK&=-K^2-G+P,\qquad \nD_BK=\nD p-KE,\qquad \nD_AE=\nD p-(E+cI)K,
 \label{eq:shape}\\
 R(X,B)B&=-(\nD_BE+E^2+3P)X \ \textrm{ for any }X\in\Gamma(\D).
 \label{eq:rb}
\end{align}
\end{lemma}
\begin{proof}
Using \eqref{eq:nullity}, \eqref{eq:charconn} and \eqref{eq:RYA} we find
\begin{gather*}
\mu cB= R(A,B)A=\nD_Ap+\bigl(c^2-B(c)-w\bigr)B,\\
-\mu cA = R(A,B)B=\bigl(B(c)-c^2+w\bigr)A+2cp-\nD_Bp .
\end{gather*}
Next,
\[
 R(X,A)A=X(c)B+cSX-T^2X-(\nabla_AT)X .
\]
Using $\nD_Ap=0$, for $X\in\Gamma(\D)$, the $B$-components of $T^2X$ and $(\nabla_AT)X$
both equal $-g( KX,p)$.
Their transverse components are $K^2X-PX$ and $(\nD_AK)X$, respectively.
This proves \eqref{eq:dc} and the first equation of \eqref{eq:shape}.
Projecting $R(X,B)A$ and $R(X,A)B$ onto $\D$ gives, respectively,
$\nD_Xp-KEX-(\nD_BK)X$ and $\nD_Xp-(E+cI)KX-(\nD_AE)X$. As both are zero, this proves
the other two equations of \eqref{eq:shape}.
Finally, $R(X,B)B=-(\nabla_BS)X-S^2X$ is orthogonal to $B$, and it is also
orthogonal to $A$ because $R(X,B)A=0$.
The projections of the two terms before the minus signs are
$(\nD_BE+2P)X$ and $(E^2+P)X$, proving \eqref{eq:rb}.
\end{proof}

The second Bianchi identity expresses $\nD_BH$ in terms of $R(X,B)B$, which
contains $\nD_BE$ by \eqref{eq:rb}. This derivative cancels if we replace
$\mu H$ by the endomorphism $G$ of \eqref{eq:defG}, as the following lemma shows.

\begin{lemma}\label{lem:bianchi}
On $\D$ one has
\begin{gather}
 dc|_\D=0,\qquad K^*p=0,\qquad [E,H]=0,\label{eq:comm}\\
 Gp=wp,\qquad \nD_BG=(cI-E)G+wE+3cP.\label{eq:G}
\end{gather}
For $X,Y\in\Gamma(\D)$ one also has
\begin{equation}\label{eq:cod}
 \mu\big((\nD_XH)Y-(\nD_YH)X\big)=cR(X,Y)B.
\end{equation}
\end{lemma}
\begin{proof}
Let $L=\kappa\PP+\mu h-\mu c\,\alpha\otimes A$. Then $LA=0$, $LB=-\mu cB$ and
$L|_\D=\kappa I+\mu H$, and \eqref{eq:nullity} becomes
$R(Y,Z)A=\alpha(Z)LY-\alpha(Y)LZ$. Let $W=A^\perp$, with the projected connection
$\nabla^W$. Differentiating this identity we get
\begin{align*}
 (\nabla_XR)(Y,Z)A&=g(TX,Z) LY-g( TX,Y) LZ+\alpha(Z)(\nabla_XL)Y-\alpha(Y)(\nabla_XL)Z\\
 &\quad-R(Y,Z)TX,
\end{align*}
and by the second Bianchi identity the cyclic sum of the right-hand side over
$X,Y,Z$ is zero. We consider this sum for $Z=A$ and $X,Y\in\Gamma(W)$, and project it
onto $W$. The terms $R(Y,A)TX$ and $R(A,X)TY$ do not contribute, because by
\eqref{eq:RYA} they are multiples of $A$. Since $LA=0$ and $TA=cB$, we obtain
\begin{equation}\label{eq:W}
 (\nabla^W_XL)Y-(\nabla^W_YL)X
 =cR(X,Y)B+c\theta(X)LY-c\theta(Y)LX .
\end{equation}
If $X,Y\in\Gamma(\D)$, the $B$-component of \eqref{eq:W} is $[E,H]=0$, because $\mu\ne0$,
and its $\D$-component is \eqref{eq:cod}. If instead $X\in\Gamma(\D)$ and $Y=B$, we use
that $\nabla^W_XB=EX$ and that $\nabla^W_B$ preserves $\D$. The $B$-component
then gives $X(c)=0$, and hence $K^*p=0$ by \eqref{eq:dc}, while the
$\D$-component is
\[
 \mu(\nD_BH)X=-cR(X,B)B+cLX-(L+\mu cI)EX .
\]
Substituting \eqref{eq:rb} and the formula for $B(c)$ in \eqref{eq:p} into
$\nD_BG=\mu\nD_BH-B(c)E-c\nD_BE$, we get the second identity in \eqref{eq:G}.
The first one follows by differentiating $K^*p=0$ along $A$, since $\nD_Ap=0$ and
$\nD_AK$ is given by \eqref{eq:shape}.
\end{proof}

\begin{lemma}\label{lem:peigen}
At every point where $cw\ne0$, the vector $p$ is an eigenvector of both $E$ and
$H$. Moreover, the identity $[P,H]=0$ holds everywhere on $M$, without any
assumption on $c$ and $w$.
\end{lemma}
\begin{proof}
By \eqref{eq:comm} we have $[E,G]=0$. Since $Gp=wp$, it follows that
$G(Ep)=E(Gp)=wEp$, that is,
\[
 (G-wI)Ep=0 .
\]
We differentiate this identity along $B$ and take the scalar product with $Ep$.
As $G-wI$ is self-adjoint and annihilates $Ep$, the term containing the
derivative of $Ep$ vanishes. Since $B(w)=4cw$, using \eqref{eq:G} we get
\[
 0=g\left((\nD_BG-4cwI)Ep,Ep\right)
   =3c\left(g( p,Ep)^2-w|Ep|^2\right).
\]
Where $cw\ne0$, this is the equality case of the Cauchy--Schwarz inequality for
$p$ and $Ep$, because $w=|p|^2$. Hence $Ep$ is a multiple of $p$, and by $Gp=wp$
so is $Hp$.
In particular $[P,H]=0$ where $cw\ne0$. The same is trivially true where $w=0$,
since there $P=0$. Finally, let $x$ be a point where $c=0$ and $w\ne0$, and let $\gamma$ be the
integral curve of $B$ with $\gamma(0)=x$. By \eqref{eq:p} the derivative of
$c(\gamma(t))$ at $t=0$ is $-w(x)\ne0$. Hence $cw\ne0$ at $\gamma(t)$ for all
sufficiently small $t\ne0$, and there $[P,H]=0$ by what we have already proved.
Letting $t\to0$, we get $[P,H]=0$ at $x$ by continuity.
\end{proof}

We now turn to the derivatives of $J$ along the characteristic foliation. By $\nD_AJ$ and
$\nD_BJ$ we mean the derivatives of the endomorphism $J|_\D$ of $\D$.
For an endomorphism $V$ of $\D$ we put
\[
 V^+=\tfrac12(V-JVJ),\qquad V^-=\tfrac12(V+JVJ),
\]
so that $V=V^++V^-$, where $V^+$ commutes with $J$ and $V^-$ anticommutes with $J$.

\begin{lemma}\label{lem:Jleaves}
The following identities hold on $\D$:
\begin{gather}
 \nD_AJ=KJ+JK^*,\qquad
 \nD_BJ=J\nD_AJ=K-JK^*J,\label{eq:Jleaves}\\
 \nD_BJ=J+K-K^*-(EJ+JE),\label{eq:JleavesB}\\
 K=\tfrac12J(2E^+-I-H)+\tfrac12\nD_BJ .\label{eq:Ksplit}
\end{gather}
\end{lemma}
\begin{proof}
By definition $hX=(\nabla_AJ)X-T(JX)+JTX$, so on $\D$ we have $\nD_AJ=H+KJ-JK$. Since
$H=J(K+K^*)$ by \eqref{eq:Ksym}, this is the first identity in \eqref{eq:Jleaves}. By
Lemma~\ref{lem:intrinsic} we have $\nabla_AJ=Q_A$ and
$\nabla_BJ=Q_B=-Q_AJ=JQ_A$. Thus
$\nD_BJ=JKJ-K^*=K-JK^*J$, where the last equality follows from
$J(K+K^*)J=K+K^*$ by \eqref{eq:Ksym}.
Next, for $X,Y\in\Gamma(\D)$ we have
\[
 (\Lie_B\Omega)(X,Y)=g\bigl(X,(\nD_BJ+EJ+JE)Y\bigr),\qquad
 d\alpha(X,Y)=g\bigl(X,(K^*-K)Y\bigr),
\]
and \eqref{eq:JleavesB} follows from \eqref{eq:LBomega}. Comparing the two expressions
of $\nD_BJ$ we get $K^*-JK^*J=J-(EJ+JE)=J-2JE^+$. The left-hand side is $2(K^*)^+$, and
taking adjoints we find $K^+=\frac12J(2E^+-I)$. Finally, \eqref{eq:Ksym} and
\eqref{eq:Jleaves} give $\nD_BJ=K+JKJ+JH$, that is, $K^-=\frac12(\nD_BJ-JH)$. The sum of
$K^+$ and $K^-$ is \eqref{eq:Ksplit}.
\end{proof}

When $E=0$ and $J$ is parallel along $B$, formula \eqref{eq:Ksplit} reduces to
$K=-\frac12J(I+H)$, which is the expression \eqref{eq:pluriT} of the pluricanonical case.

\begin{lemma}\label{lem:Zcomm}
The endomorphisms $K$, $K^*$ and $\nD_BJ$ anticommute with $H$, and $\nD_AJ$ commutes with
$H$.
\end{lemma}
\begin{proof}
Let $Z=\frac12\nD_AJ$. It is skew-adjoint and anticommutes with $J$. By
Lemma~\ref{lem:Jleaves} we have $\nD_BJ=2JZ$ and
\[
 K=J\bigl(E^+-\tfrac12I-\tfrac12H+Z\bigr).
\]
Since $E$ commutes with $H$ by \eqref{eq:comm} and $J$ anticommutes with $H$, both $E^+$
and $E^-$ commute with $H$. Therefore all the assertions follow if we prove that
$[Z,H]=0$.
We differentiate the identity $JH=-(K+K^*)$ along $A$ and compare the parts of the two
sides that commute with $J$. The derivative of the left-hand side is $2ZH+J\nD_AH$. The
endomorphism $ZH$ commutes with $J$. Moreover, differentiating $JH+HJ=0$ we get
$J\nD_AH+(\nD_AH)J=-2(ZH+HZ)$, and hence $(J\nD_AH)^+=-(ZH+HZ)$. Therefore the part of
the left-hand side that commutes with $J$ is $[Z,H]$. By \eqref{eq:shape}, the derivative
of the right-hand side is
\[
 K^2+(K^*)^2+2G-2P=\tfrac12(K+K^*)^2+\tfrac12(K-K^*)^2+2G-2P .
\]
Here $(K+K^*)^2=(JH)^2=H^2$. Moreover $K-K^*=2J(E^+-\frac12I+Z)$, and
\[
 \bigl(J(E^+-\tfrac12I+Z)\bigr)^2=-(E^+-\tfrac12I)^2+Z^2+[Z,E^+],
\]
where $[Z,E^+]$ anticommutes with $J$. Since also $G^+=\kappa I-cE^+$, we obtain
\begin{equation}\label{eq:ZHcomm}
 [Z,H]=\tfrac12H^2-2(E^+-\tfrac12I)^2+2Z^2+2(\kappa I-cE^+-P^+) .
\end{equation}
By Lemma~\ref{lem:peigen} also $P^+$ commutes with $H$, so \eqref{eq:ZHcomm} shows that
$[Z,H]-2Z^2$ commutes with $H$. On the other hand, by the cyclicity of the trace,
$\tr(V[Z,H])=0$ for every endomorphism $V$ of $\D$ that commutes with $H$ or with $Z$.
Taking $V=[Z,H]-2Z^2$ and $V=2Z^2$, and adding, we get $\tr\bigl([Z,H]^2\bigr)=0$. As $Z$
is skew-adjoint and $H$ is self-adjoint, $[Z,H]$ is self-adjoint, and hence it vanishes.
\end{proof}

\section{Total geodesicity of the leaves and parallelism of \texorpdfstring{$J$}{J}}\label{sec:vanish}

In this section we prove that the characteristic foliation is totally geodesic and that
$J$ is parallel along its leaves.

\begin{proposition}\label{prop:pzero}
The characteristic foliation $\V=\Span\{A,B\}$ is totally geodesic, that is,
$p=0$.
\end{proposition}
\begin{proof}
Suppose, by contradiction, that $p$ is nonzero at some point. Then $w>0$ on an open
set, and $c$ cannot vanish identically there, because \eqref{eq:p} would give
$0=B(c)=-w$. Hence there is a nonempty connected open set $\mathcal O$ on which
$cw\ne0$. The function $c$ is not constant on any open subset of $\mathcal O$,
otherwise $w=c(c-\mu)$ would be constant as well by \eqref{eq:p}, whereas
$B(w)=4cw\ne0$.
On $\mathcal O$ we put $u=p/\sqrt w$ and $v=Ju$. By Lemma~\ref{lem:peigen} there are
functions $b$ and $\lambda$ on $\mathcal O$ such that
\begin{equation}\label{eq:uv}
 Eu=b u,\quad Hu=\lambda u,\quad
 w=\kappa+\mu\lambda-cb,\quad
 Ku=-\lambda v,\quad \nD_Au=\nD_Bu=0 .
\end{equation}
Indeed, the third equality is $Gu=wu$. Since $K^*p=0$ by \eqref{eq:comm} and
$K+K^*=-JH$, we have $Ku=-JHu=-\lambda v$. Finally, $u$ is parallel along $A$ and
$B$ because $\nD_Ap=0$, $\nD_Bp=2cp$ and $B(w)=4cw$.
There are two possibilities: either $\lambda\ne0$ at some point of $\mathcal O$, or
$\lambda=0$ at every point of $\mathcal O$. We show that both are impossible.

\smallskip\noindent\emph{Case 1: $\lambda\ne0$ at some point of $\mathcal O$.}
By continuity $\lambda\ne0$ on a nonempty open subset of $\mathcal O$, and we work on
this subset. Since $K^*u=0$ and $\nD_Au=0$, the first identity in \eqref{eq:Jleaves} gives
\[
 \nD_Av=(\nD_AJ)u=Kv .
\]
By \eqref{eq:shape} and $Gu=Pu=wu$ we have $(\nD_AK)u=-K^2u=\lambda Kv$. The
derivative of $Ku=-\lambda v$ along $A$ is therefore
$-A(\lambda)v=2\lambda\nD_Av$. As $v$ has unit length, the two sides are orthogonal,
so both are zero and $\nD_Av=Kv=0$. By \eqref{eq:Jleaves} also
$\nD_Bv=(\nD_BJ)u=J(\nD_AJ)u=0$. Applying \eqref{eq:Ksplit} to $u$ we then get
$-\lambda v=\frac12J(2E^+u-u-\lambda u)$, that is, $2E^+u=(1-\lambda)u$. As
$2E^+u=Eu-JEv$ and $Eu=bu$, it follows that $Ev=(1-\lambda-b)v$.

Differentiating $Kv=0$ along $A$ and using \eqref{eq:shape} and $Pv=0$, we get
$Gv=0$. The derivative of this identity along $B$ gives $wEv=0$ by \eqref{eq:G}, so
$Ev=0$ and $b=1-\lambda$. Since $Hv=-\lambda v$, the identity $Gv=0$ now reads
$\kappa-\mu\lambda=0$. Thus $\lambda=\kappa/\mu$ and $b$ are constant, and
$w=2\kappa-bc$. If $b=0$, then $w$ is constant, which contradicts $B(w)=4cw\ne0$. If
$b\ne0$, then differentiating $w=2\kappa-bc$ along $B$ and using \eqref{eq:p} we get
\[
 3bc^2+(b\mu-b^2-8\kappa)c+2b\kappa=0 .
\]
Hence at every point $c$ is a real root of a fixed quadratic polynomial. By
continuity $c$ is locally constant, a contradiction.

\smallskip\noindent\emph{Case 2: $\lambda=0$ at every point of $\mathcal O$.}
In this case $Hu=0$ on $\mathcal O$. As $H$ anticommutes with $J$, also $Hv=0$, so that
$u$ and $v$ belong to $\mathcal U=\ker H$. We shall work on $\mathcal U$, because
there $K+K^*=-JH=0$, that is, $K$ is skew-adjoint. The rank of $H$ is constant near
a point where it is maximal, so after shrinking $\mathcal O$ we may assume that
$\mathcal U$ is a vector bundle. By \eqref{eq:comm} and Lemma~\ref{lem:Zcomm},
$J,E,K,K^*$ preserve both $\mathcal U$ and its orthogonal complement in $\D$.
Let $\pi$ denote the orthogonal projection of $\D$ onto $\mathcal U$.
For any such endomorphism $F$ and any section $Y$ of $\mathcal U$ we have
\[
 (\nabla^{\mathcal U}_X(F|_{\mathcal U}))Y
 =\pi\bigl((\nD_XF)Y\bigr), \qquad \nabla^{\mathcal U}_XY=\pi\nD_XY .
\]
Indeed, $\pi F=F\pi$. In the rest of this case we work on $\mathcal U$
and retain the notation $\nD$ for the induced connection.
On $\mathcal U$ we have $G=\kappa I-cE$. In the formula for $\nD_AK$ in
\eqref{eq:shape} the left-hand side is now skew-adjoint and the right-hand side is
self-adjoint, so both vanish. Moreover, \eqref{eq:shape} gives
$\nD_AE-\nD_BK=[K,E]-cK$, and the skew-adjoint part of this identity is
$\nD_BK=cK$. Hence
\begin{equation}\label{eq:kernelp}
 cE=\kappa I+K^2-P,\qquad \nD_BK=cK .
\end{equation}
We next compute $\nD_Bv=(\nD_BJ)u$ in two ways. On $\mathcal U$ we have $K^*=-K$, so
\eqref{eq:JleavesB} and \eqref{eq:Jleaves} give
$\nD_BJ=J+2K-(EJ+JE)$ and $\nD_BJ=K+JKJ$. As $Ku=0$ and $Eu=bu$, it follows that
\[
 \nD_Bv=(1-b)v-Ev,\qquad \nD_Bv=JKv .
\]
Let $m=|Kv|^2=-g(K^2v,v)$, so that $|\nD_Bv|^2=m$ by the second
formula. We multiply the first formula by $c$ and use \eqref{eq:kernelp}, $Pv=0$ and
$cb=\kappa-w$. We obtain $c\nD_Bv=(c+w-2\kappa)v-K^2v$, and the scalar product with
$v$ gives
\[
 m=2\kappa-w-c,\qquad -K^2v=mv+c\nD_Bv .
\]
Since $\nD_B(K^2)=2cK^2$, it follows that $B(m)=2cm+2c|\nD_Bv|^2=4cm$. Also
$B(w)=4cw$, so the function $m+w=2\kappa-c$ satisfies $B(m+w)=4c(m+w)$, that is,
\[
 B(c)=4c(c-2\kappa).
\]
Comparing with \eqref{eq:p} we find $w=-3c^2+(8\kappa-\mu)c$. Differentiating this
equality along $B$ and dividing by $4c$ we get
\[
 -3c^2+(8\kappa-\mu)c=(-6c+8\kappa-\mu)(c-2\kappa).
\]
The coefficients of $c^2$ on the two sides are different, so again $c$ is at every
point a real root of a fixed quadratic polynomial, and we reach the same
contradiction as in Case~1.
\end{proof}

\begin{proposition}\label{prop:Zzero}
The almost complex structure $J$ is parallel along the characteristic foliation, that is,
$\nabla_AJ=\nabla_BJ=0$. Moreover $d\alpha(JX,JY)=d\alpha(X,Y)$ for all
$X,Y\in\Gamma(TM)$.
\end{proposition}
\begin{proof}
By Proposition~\ref{prop:pzero} the bundles $\V$ and $\D$ are parallel along the leaves of
$\V$. On the oriented plane bundle $\V$ the induced metric connection preserves $J$, so we
only have to consider $J|_\D$. As in the proof of Lemma~\ref{lem:Zcomm}, let
$Z=\frac12\nD_AJ$, so that $\nD_BJ=2JZ$ and
\begin{equation}\label{eq:KZ}
 K=J\bigl(E^+-\tfrac12I-\tfrac12H+Z\bigr).
\end{equation}
We have to prove that $Z=0$. By Lemma~\ref{lem:Zcomm}, $Z$ commutes with $H$. Hence it
preserves $\operatorname{im}H$ and its orthogonal complement $\ker H$, and we prove that it
vanishes on each of them. Since $p=0$, equations \eqref{eq:p} and \eqref{eq:shape} are now
\begin{equation}\label{eq:AK}
 \nD_AK=-K^2-G,\quad \nD_AE=-(E+cI)K,\quad \nD_BK=-KE,\quad B(c)=c(c-\mu).
\end{equation}

\smallskip\noindent\emph{Step 1.   }
Since $\nD_AE$ is self-adjoint, \eqref{eq:AK} gives $(E+cI)K=K^*(E+cI)$.
By \eqref{eq:KZ} we have $K^*=-J(E^+-\tfrac12I+\tfrac12H+Z)$, and $E^+$, $E^-$ commute with $H$.
Therefore
\[
 \begin{aligned}
 0&=-J\big((E+cI)K-K^*(E+cI)\big)\\
  &=(E^++cI)(2E^+-I)+E^-H+[Z,E^-]+[E^+,E^-]+\{E^++cI,Z\}.
 \end{aligned}
\]
The first three terms commute with $J$, and the last two anticommute with it.
Thus
\begin{equation}\label{eq:Z1}
 E^-H=-(E^++cI)(2E^+-I)-[Z,E^-],\qquad [E^+,E^-]=-\{E^++cI,Z\},
\end{equation}
where $\{V,V'\}=VV'+V'V$. Differentiating \eqref{eq:Ksym} along $B$ gives
\[
 2ZH+\nD_BH=-J(KE+EK^*)=-HE^++\{E^+-\tfrac12I,E^-\}+[Z,E^+]+\{Z,E^-\}.
\]
Only the last term on the right is skew-adjoint. Comparing the self-adjoint
and skew-adjoint parts gives
\begin{equation}\label{eq:Z2}
 \nD_BH=-HE^++\{E^+-\tfrac12I,E^-\}+[Z,E^+],\qquad \{Z,E^-\}=2HZ .
\end{equation}

\smallskip\noindent\emph{Step 2.  }
We compute the anticommutator of $Z$ with $(E^++cI)(2E^+-I)$ in two ways. First, by
\eqref{eq:Z2} the endomorphism $E^--H$ anticommutes with $Z$, so that
$[Z,E^-]=[Z,E^--H]=2Z(E^--H)$, and the first identity in \eqref{eq:Z1} becomes
\[
 (E^++cI)(2E^+-I)=-(E^--H)H-H^2-2Z(E^--H).
\]
On the right-hand side the first and the third term anticommute with $Z$, while $H^2$
commutes with it. Therefore
\begin{equation}\label{eq:anticomm}
 \{(E^++cI)(2E^+-I),Z\}=-2H^2Z .
\end{equation}
Secondly, $\nD_BH$ commutes with $H$, because all the terms in its expression
\eqref{eq:Z2} do, and hence so does $[\nD_BH,E^+]$. On the other hand, differentiating
$[H,E^+]=0$ we get $[\nD_BH,E^+]=-[H,\nD_BE^+]$. But an endomorphism $V'=[H,V]$ that
commutes with $H$ is zero, because also $V'^*$ commutes with $H$ and hence
$|V'|^2=\tr([H,V]V'^*)=\tr(V[V'^*,H])=0$. Thus $[\nD_BH,E^+]=0$, and by \eqref{eq:Z2} and \eqref{eq:Z1} this means that
\[
 [E^+,[E^+,Z]]+\{E^+-\tfrac12I,\{E^++cI,Z\}\}=0 .
\]
Expanding, the left-hand side is $\{(E^++cI)(2E^+-I),Z\}$. Comparing with
\eqref{eq:anticomm} we conclude that $H^2Z=0$. As $H$ is self-adjoint, $HZ=ZH=0$, that is,
$Z$ vanishes on $\operatorname{im}H$.

\smallskip\noindent\emph{Step 3. }
Every nonempty open set contains a point where the rank of $H$ is
maximal on that set, and hence locally constant. By continuity it suffices
to work on an open set $\mathcal O$ of constant rank. We restrict the
endomorphisms and project the connection onto $\mathcal U=\ker H$ as in
Case~2 of Proposition~\ref{prop:pzero}. Since $\nD_BJ=2JZ$ preserves
$\mathcal U$, its projection here is its actual restriction.
On $\mathcal U$ the operator $K$ is skew-adjoint. The argument that
gave \eqref{eq:kernelp}, now with $p=0$, shows that $cE=\kappa I+K^2$ and $\nD_BK=cK$. Since
$\nD_BK=-KE$, we have $KE=-cK$, and multiplying the first identity by $K$ we get
\[
 K^3=-(\kappa+c^2)K .
\]
Differentiating this equality along $B$ and using it again, we find $c(\kappa+\mu c)K=0$.
Suppose that $c$ and $K$ are both nonzero at some point. Then $\kappa+\mu c=0$ near it, so
$c$ is constant there, and $c=\mu$ by \eqref{eq:AK}. Hence $\kappa+c^2=0$ and $K^3=0$, which
is impossible for a nonzero skew-adjoint endomorphism. Thus $K=0$ at every point where
$c\ne0$, and there $\nD_BJ=K+JKJ=0$ on $\mathcal U$.
On the interior of the set where $c=0$ we have $K^2=-\kappa I$ and $KE=0$. If $\kappa=0$, then
$K=0$ and $\nD_BJ=0$ as before. If $\kappa\ne0$, then $K$ is invertible, so $E=0$ and
$\nD_BK=0$. By \eqref{eq:JleavesB} we have $\nD_BJ=J+2K$ on $\mathcal U$, and therefore
$\nD_B\nD_BJ=\nD_BJ$. Since $|J|$ is constant, differentiating $|J|^2$ twice along $B$ we get
$\langle J,\nD_BJ\rangle=0$ and
\[
 |\nD_BJ|^2=-\langle J,\nD_B\nD_BJ\rangle=-\langle J,\nD_BJ\rangle=0 .
\]
By continuity $\nD_BJ=2JZ$ vanishes on $\mathcal U$ at every point of $\mathcal O$. This
completes the proof that $Z=0$.
Finally, we have $d\alpha(X,Y)=g((T-T^*)X,Y)$. By \eqref{eq:charconn} with $p=0$ the mixed components
of $d\alpha$ on $\V\oplus\D$ are zero. On $\V$ the invariance under $J$ is automatic, and on
$\D$ it holds because $K-K^*=J(2E^+-I)$ commutes with $J$.
\end{proof}

\section{The transverse operators}\label{sec:operators}

We now prove that the function $c$, defined by \eqref{eq:c}, is constant, and we determine the endomorphisms $E$, $H$ and $K$. Recall that by
Proposition~\ref{prop:Zzero} and \eqref{eq:Ksplit} we have
\begin{equation}\label{eq:Kfinal}
 K=\tfrac12J(2E^+-I-H).
\end{equation}

\begin{lemma}\label{lem:scalar}
The endomorphisms $E^+$, $E^-$ and $H$ commute with each other and satisfy
\begin{equation}\label{eq:algebra}
 E^-H=-(E^++cI)(2E^+-I),\qquad H^2=(2E^+-I)^2+4cE^+-4\kappa I .
\end{equation}
Their derivatives along $A$ and $B$ are
\begin{gather}
 \nD_AE^+=0,\quad \nD_AH=2J(cE^--\mu H),\quad
 \nD_AE^-=\tfrac12J\bigl((E^++cI)H+(2E^+-I)E^-\bigr),\label{eq:alongA}\\
 \nD_BE^+=-\tfrac12(2E^++cI)(2E^+-I),\qquad
 \nD_BH=(2E^+-I)E^--HE^+.\label{eq:alongB}
\end{gather}
Moreover
\begin{equation}\label{eq:scalar}
 \big(2\kappa+c(\mu-1)\big)E^+=\tfrac12 c^2I .
\end{equation}
\end{lemma}
\begin{proof}
We already know that $E^+$ and $E^-$ commute with $H$. As $\nD_AJ=\nD_BJ=0$, the second
identity in \eqref{eq:Z1} gives $[E^+,E^-]=0$, the first one is the first identity in
\eqref{eq:algebra}, and \eqref{eq:Z2} gives the formula for $\nD_BH$. Moreover, the
derivatives along $A$ and $B$ of endomorphisms commuting or anticommuting with $J$ have the
same property.
By \eqref{eq:Kfinal} we have $4K^2=H^2-(2E^+-I)^2$. We substitute \eqref{eq:Kfinal} into the
equation $\nD_AK=-K^2-G$ and compare the parts that anticommute with $J$. This gives the
formula for $\nD_AH$. The parts that commute with $J$ give
\[
 J\nD_AE^+=\tfrac14(2E^+-I)^2-\tfrac14H^2-\kappa I+cE^+ .
\]
The left-hand side is skew-adjoint and the right-hand side is self-adjoint, so both vanish.
In the same way, the parts of $\nD_AE=-(E+cI)K$ and $\nD_BK=-KE$ that anticommute and,
respectively, commute with $J$ give the formulas for $\nD_AE^-$ and $\nD_BE^+$, in view of
\eqref{eq:algebra}.
It remains to prove \eqref{eq:scalar}. We differentiate the second identity in
\eqref{eq:algebra} along $B$. By \eqref{eq:alongB}, \eqref{eq:algebra} and
$B(c)=c(c-\mu)$, the derivatives of its two sides are, respectively,
\begin{gather*}
 -2(2E^++cI)(2E^+-I)^2-8c(E^+)^2+8\kappa E^+,\\
 -2(2E^++cI)(2E^+-I)^2-2c(2E^++cI)(2E^+-I)+4c(c-\mu)E^+ .
\end{gather*}
After expanding, the terms in $(E^+)^2$ cancel and we are left with \eqref{eq:scalar}.
\end{proof}

\begin{proposition}\label{prop:alternative}
The function $c$ is constant, and one of the following cases occurs:
\begin{enumerate}
\item $c=0$ and $E=0$. In this case $S=0$,
$H^2=(1-4\kappa)I$ and $K=-\frac12J(I+H)$;
\item $c=0$ and $E$ is not identically zero. In this case $\kappa=0$,
$H^3=H$, $EH=0$, and $K=-JP_+$, where $P_+$ is the orthogonal projection onto
$\ker(H-I)$. Moreover, on $\ker H$ one has $E^+=\frac12I$;
\item $c=\mu$, and either
\begin{equation}\label{eq:one}
 \kappa=\frac{c}{2}, \quad E=\frac12I, \quad H=0, \quad K=0,
\end{equation}
or
\begin{equation}
 \kappa=c=-2, \quad E=I+H, \quad H^2=I, \quad K=\frac12J(I-H) .\label{eq:two}
\end{equation}
\end{enumerate}
In all cases $H$ has constant eigenvalues and $\nD_BH=0$, while
$\nD_AH=-2\mu JH$ if $c=0$ and $\nD_AH=0$ if $c=\mu$.
\end{proposition}

\begin{proof}
We first prove that $c$ is constant. Where $c\ne0$, the coefficient
$2\kappa+c(\mu-1)$ in \eqref{eq:scalar} is nonzero, so $E^+=sI$ with
\[
 s=\frac{c^2}{2(2\kappa+c(\mu-1))},\qquad
 B(s)=-\tfrac12(2s+c)(2s-1),
\]
where the second equality follows from \eqref{eq:alongB}. Set $d=2\kappa+c(\mu-1)$.
The first equality gives $B(s)=c^2(c-\mu)(4\kappa+c(\mu-1))/(2d^2)$.
Equating the two expressions and multiplying by $2d^2/c$ we get
\begin{equation}\label{eq:cubic}
 (2\mu-1)c^3+(6\kappa-2\mu^2+2\mu)c^2
       +(2\kappa-8\kappa\mu)c-4\kappa^2=0.
\end{equation}
This polynomial is not identically zero. In fact, if the first and the last coefficient
vanish, then $\mu=1/2$ and $\kappa=0$, and the coefficient of $c^2$ is $1/2$. Hence $c$ is
locally constant where it is nonzero, and there $c=\mu$ because $B(c)=c(c-\mu)$. Thus $c$
takes only the values $0$ and $\mu$, and since $M$ is connected it is constant.

\smallskip\noindent\emph{The case $c=0$. }
Now \eqref{eq:scalar} reads $\kappa E^+=0$.
If $\kappa\ne0$, then $E^+=0$, and \eqref{eq:algebra} gives $E^-H=0$ and
$H^2=(1-4\kappa)I$. If $\kappa\ne1/4$, then $H$ is invertible and $E^-=0$. If $\kappa=1/4$,
then $H=0$, and \eqref{eq:alongB} gives $0=\nD_BH=-E^-$. In both cases $E=0$.
If $\kappa=0$, then $G=\mu H$ and \eqref{eq:G} yields $\nD_BH=-EH$. The left-hand side
anticommutes with $J$, and so does $E^+H$, whereas $E^-H$ commutes with $J$. Hence $E^-H=0$,
and \eqref{eq:algebra} becomes
\[
 E^+(2E^+-I)=0,\qquad H^2=(2E^+-I)^2=I-2E^+ .
\]
Therefore $2E^+$ is the orthogonal projection onto $\ker H$, and $H^2=I$ on
$(\ker H)^\perp$. In particular $H^3=H$. Since $E^+$ and $E^-$ vanish on $(\ker H)^\perp$, we
have $EH=0$. The rank of $2E^+$ is constant by continuity, and $E=0$ if and only if
$\ker H=0$. By \eqref{eq:Kfinal}, $K$ vanishes on $\ker H$ and equals $-\frac12J(I+H)$ on its
orthogonal complement, that is, $K=-JP_+$.
This gives cases (i) and (ii). In case (i) we also have $SA=\nabla_AB=0$ by
\eqref{eq:charconn}, so that $S=0$.

\smallskip\noindent\emph{The case $c=\mu\ne0$. }
Since $c\ne0$, \eqref{eq:scalar} yields $E^+=sI$, where $s$ is constant because $c$ is.
Hence $\nD_BE^+=0$, and the first formula in \eqref{eq:alongB} yields
\[
 (2s+c)(2s-1)=0 .
\]
If $s=\frac12$, then \eqref{eq:algebra} gives $E^-H=0$ and $H^2=(2c-4\kappa)I$, while
\eqref{eq:alongB} gives $\nD_BH=-\frac12H$. Differentiating $H^2$ along $B$ we get
$H^2=0$, hence $H=0$ and $\kappa=c/2$. Now \eqref{eq:alongA} gives $0=\nD_AH=2cJE^-$, so
$E=\frac12I$, and $K=0$ by \eqref{eq:Kfinal}. This gives \eqref{eq:one}.
If $s\ne\frac12$, then $s=-c/2$ and $c\ne-1$. From \eqref{eq:scalar} we get
$\kappa=-c^2/2$, and \eqref{eq:algebra} becomes
\[
 E^-H=\tfrac12c(c+1)I,\qquad H^2=(c+1)^2I .
\]
Hence $E^-=qH$ with $q=\frac{c}{2(c+1)}$. In \eqref{eq:alongA} we then have
$\nD_AH=2c(q-1)JH$ and
\[
 \nD_AE^-=\tfrac12J\bigl(\tfrac c2-q(c+1)\bigr)H=0 .
\]
As $E^-=qH$ and $q\ne0$, it follows that $q=1$, that is, $c=-2$. Therefore $\kappa=-2$,
$s=1$, $H^2=I$ and $E=I+H$, and \eqref{eq:Kfinal} gives $K=\frac12J(I-H)$. This is \eqref{eq:two}.
The formulas for $\nD_AH$ and $\nD_BH$ in the statement follow from \eqref{eq:alongA} and
\eqref{eq:alongB} in each case.
\end{proof}

\section[Local models and proof of Theorem A]{Local models and proof of
\texorpdfstring{Theorem~\ref{thm:A}}{Theorem A}}\label{sec:models}

Proposition~\ref{prop:alternative} leaves four possibilities for $c$, $E$, $H$ and
$K$, which correspond to the four models of Theorem~\ref{thm:A}. To complete the
proof of the theorem, we now find the local form of $g$ and $J$ in each case, and we
check that, conversely, the models satisfy \eqref{eq:nullity}.

We shall use the following consequence of the nullity condition \eqref{eq:nullity}. For
$X,Y\in\Gamma(\D)$ we have 
\begin{equation}\label{eq:Kcod}
 (\nD_XK)Y=(\nD_YK)X .
\end{equation}
Indeed, since $p=0$ we have $T\V\subset\V$ and $T\D\subset\D$, and \eqref{eq:Kcod} is
the projection of $R(X,Y)A=0$ onto $\D$.

\subsection{The commuting cases}
By \eqref{eq:c} the vector fields $A$ and $B$ commute if and only if $c=0$, that is, in
cases \textup{(i)} and \textup{(ii)} of Proposition~\ref{prop:alternative}. In case
\textup{(i)} we have $S=0$, so the Lee form is parallel. Then $M$ is almost Vaisman by
Proposition~\ref{prop:parallelpluri}, and Theorem~\ref{thm:contact} gives model
\textup{(i)}.

From now on we consider case \textup{(ii)}. Let $V_\pm=\ker(H\mp I)$,
$V=V_+\oplus V_-$ and $U=\ker H$.
Since $J$ anticommutes with $H$, it exchanges $V_+$ and $V_-$, which therefore have
the same rank $m$, and it preserves $U$. As $J^2=-I$, the rank of $U$ is even, say
$2\ell$, and $m+\ell=n$. By Proposition~\ref{prop:alternative} we have $K=-JP_+$,
while $E$ vanishes on $V$ and $E^+=\frac12I$ on $U$. In particular $\ell>0$, because
$E$ is not identically zero, and $\operatorname{div}B=\tr E=\ell$.

We claim that $\nD_XH=0$ for all $X\in\Gamma(\D)$. Let
\[
 b(X,Y,Z)=g((\nD_XH)Y,Z),\qquad X,Y,Z\in\Gamma(\D).
\]
Since $c=0$ and $\mu\ne0$, \eqref{eq:cod} and the self-adjointness of $H$
make $b$ totally symmetric. The spectrum of $H$ is contained in
$\{0,1,-1\}$, with $V_+=V_-=0$ when $m=0$. If
$HY=\lambda Y$ and $HZ=\nu Z$, where $\lambda,\nu\in\{0,1,-1\}$, then
\begin{equation}\label{eq:beigen}
 b(X,Y,Z)=(\lambda-\nu)\,g(\nabla_XY,Z).
\end{equation}
In particular $b$ vanishes if $Y$ and $Z$ belong to the same eigenbundle, and by
symmetry it vanishes whenever two of its arguments do. Thus it is enough to consider
$X\in\Gamma(V_-)$, $Y\in\Gamma(U)$ and $Z\in\Gamma(V_+)$. Since $K=-JP_+$, we have
$KX=KY=0$, so \eqref{eq:Kcod} gives $K\PP[X,Y]=0$, that is, $[X,Y]$ has no component
in $V_+$. On the other hand, by \eqref{eq:beigen} and the symmetry of $b$,
\[
 g(\nabla_XY,Z)=-b(X,Y,Z),\qquad g(\nabla_YX,Z)=-\tfrac12b(X,Y,Z).
\]
Therefore $0=g([X,Y],Z)=-\frac12b(X,Y,Z)$, which proves the claim.

By Proposition~\ref{prop:alternative} we have $\nD_AH=-2\mu JH$ and $\nD_BH=0$, and we
have just proved that $\nD_XH=0$ for $X\in\Gamma(\D)$. Hence, if $Y\in\Gamma(U)$, then
$(\nD_XH)Y=0$ for every $X\in\Gamma(TM)$. Differentiating $HY=0$ we get
$H\nD_XY=0$, that is, $\nD_XY\in\Gamma(U)$. Thus $U$ is parallel with respect to $\nD$,
and so is its orthogonal complement $V$ in $\D$.
We now consider the Levi-Civita connection. Since $p=0$ and $c=0$, by
\eqref{eq:charconn} we have $SA=SB=TA=TB=0$, while $S=E$ and $T=K$ on $\D$. Therefore
$S$ takes values in $U$ and $T$ takes values in $V$. For $Y\in\Gamma(U)$ and
$X\in\Gamma(TM)$ it follows that
\[
 \nabla_XB=SX\in\Gamma(U),\qquad g(\nabla_XY,A)=-g(Y,TX)=0 .
\]
Hence $U\oplus\R B$ is parallel with respect to $\nabla$, and so is its orthogonal
complement $V\oplus\R A$.

The local Riemannian product theorem states the existence of factors $(C,g_C)$ and
$(P,g_P)$ tangent respectively to $V\oplus\R A$ and $U\oplus\R B$.
We have $\nabla_XA=TX=0$ for $X$ tangent to $P$, and $\nabla_XB=SX=0$ for $X$ tangent
to $C$. Hence $A$ and $B$ are vector fields on $C$ and on $P$, respectively. In
particular $\alpha$ and $d\alpha$ are differential forms on $C$.
We show that also $J|_V$ is defined on $C$. As $K=-JP_+$, on $V$ we have $K-K^*=-J$,
and hence
\begin{equation}\label{eq:dalphaV}
 d\alpha(X,Y)=g((K-K^*)X,Y)=g(X,JY)=\Omega(X,Y)
\end{equation}
for $X,Y\in\Gamma(V)$. Thus $J|_V$ is determined by $g_C$ and $d\alpha$, so it does not
depend on the point of $P$. We can therefore define a tensor field $\varphi$ on $C$ by
$\varphi|_V=J|_V$ and $\varphi A=0$. For $m\ge1$ we put
\[
 \widehat g=\tfrac14g_C,\qquad \widehat\eta=\tfrac12\alpha,\qquad \xi=2A .
\]
Since $d\alpha(A,\cdot)=0$, it follows from \eqref{eq:dalphaV} that
$d\widehat\eta=2\widehat g(\cdot,\varphi\cdot)$, so $(\varphi,\xi,\widehat\eta,\widehat g)$
is a contact metric structure on $C$. As $\frac12\Lie_\xi\varphi=h|_{TC}$, the restriction
of \eqref{eq:nullity} to $C$ says that $C$ is a contact metric $(0,4\mu)$-space. When
$m=0$, $C$ is a line with unit vector field $A$.

We now consider the factor $P$. Here $m\ge0$ is again arbitrary. We put
\[
 \omega_U=\Omega-d\alpha-\alpha\wedge\theta .
\]
Since $T$ and $T^*$ vanish on $U\oplus\V$, we have $d\alpha(X,\cdot)=0$ for $X$ in
$U\oplus\V$. Together with \eqref{eq:dalphaV}, this shows that $\omega_U$ coincides with
$\Omega$ on $U$ and vanishes if one of its arguments belongs to $V\oplus\V$. Moreover
$d\omega_U=\theta\wedge\omega_U$ by \eqref{eq:setting}. Hence, for $X$ tangent to $C$,
both $\iota_X\omega_U$ and $\iota_Xd\omega_U$ are zero, so $\Lie_X\omega_U=0$ and
$\omega_U$ is a differential form on $P$. As $J|_U$ is determined by $g_P$ and $\omega_U$,
it is defined on $P$ as well.
Locally we have $\theta=dt$, and the flow of $B=\partial_t$ identifies $P$ with
$I\times N$, where $I$ is an interval and $N$ is a hypersurface on which $t$ is constant.
Since $\iota_B\omega_U=0$ and $d(e^{-t}\omega_U)=0$, the form $e^{-t}\omega_U$ is
invariant under the flow of $B$. Therefore $\omega_U=e^t\omega_N$, where $\omega_N$ is a
symplectic form on $N$. If $J_t$ denotes the almost complex structure induced by $J|_U$ on
$\{t\}\times N$, we conclude that
\[
 g_P=dt^2+e^tg_{N,t},\qquad g_{N,t}=-\omega_N(\cdot,J_t\cdot).
\]
Conversely, consider a metric $g$ and an almost complex structure $J$ as in model
\textup{(ii)} of Theorem~\ref{thm:A}. Then
\[
 \Omega=d\alpha+\alpha\wedge dt+e^t\omega_N ,
\]
where $d\alpha=0$ if $m=0$, and differentiating we get \eqref{eq:setting} with
$\theta=dt$. It remains to verify \eqref{eq:nullity} with $\kappa=0$. Since $J_t$ does not
depend on the point of the first factor, $h$ vanishes on $TN$, and $hB=0$ because
$[A,B]=0$. If $m\ge1$, on the first factor $h$ coincides with $\widehat h$, and
\eqref{eq:nullity} follows from the contact metric $(0,4\mu)$ condition as in
Theorem~\ref{thm:contact}, because $g$ is a Riemannian product. If $m=0$, then $A$ is
parallel and $h=0$, so both sides of \eqref{eq:nullity} are zero.

\subsection{The warped case}
In case \eqref{eq:one} we have $E=\frac12I$ and $H=K=0$, so \eqref{eq:c} and
\eqref{eq:charconn} give
\begin{equation}\label{eq:warpS}
 S=\tfrac12\PP-c\alpha\otimes A,\qquad
 T=c\alpha\otimes B,\qquad h=c(\alpha\otimes A-\theta\otimes B).
\end{equation}
We now prove that the formulas for $S$ and $T$ determine the local form of the metric.
Here $c=\mu\ne0$, but in the next proposition we also include $c=0$, because this case will be needed in
Sections~\ref{sec:consequences} and~\ref{sec:global}.

\begin{proposition}\label{thm:warped}
Let $c$ be a real constant.
\begin{enumerate}
\item If $S$ and $T$ are given by \eqref{eq:warpS} on an LCAK manifold, then the
manifold is locally isomorphic to the model \eqref{eq:warpmetric}, where $N$ is almost
K\"ahler.
\item Conversely, for every almost K\"ahler manifold $N$, the model
\eqref{eq:warpmetric} on $\R_t\times\R_s\times N$ is LCAK and satisfies
\eqref{eq:warpS}. It also satisfies \eqref{eq:nullity} with $(\kappa,\mu)=(c/2,c)$ and,
if $c=0$, with $\kappa=0$ and every $\mu$. It is LCK if and only if $N$ is K\"ahler, and
it is complete if $N$ is complete.
\end{enumerate}
\end{proposition}
\begin{proof}
\textup{(i)} We first find suitable local coordinates. Locally we can write $\theta=dt$.
Since $d\alpha(X,Y)=g((T-T^*)X,Y)$, the expression of $T$ in \eqref{eq:warpS} yields
$d\alpha=c\,\alpha\wedge dt$. Hence the form $e^{ct}\alpha$ is closed, and locally it
can be written as $ds$ for some function $s$. The vector fields $B$ and $e^{-ct}A$
commute, because $[B,A]=TB-SA=cA$, and their flows preserve $dt$ and $ds$. Therefore they
also preserve $\D=\ker dt\cap\ker ds$, which is integrable. It follows that $M$ is locally
a product $I\times I'\times N$, where $I$ and $I'$ are intervals with coordinates $t$ and
$s$, $N$ is an integral manifold of $\D$, and
\[
 B=\partial_t,\qquad e^{-ct}A=\partial_s,\qquad \D=TN .
\]
As $A$ and $B$ are unit vector fields, orthogonal to each
other and to $\D$, we have $g=dt^2+e^{-2ct}ds^2+g|_\D$. It remains to describe $g|_\D$.
If $X$ and $Y$ are lifts of vector fields on $N$, from \eqref{eq:warpS} we get
\[
 (\Lie_Bg)(X,Y)=2g(SX,Y)=g(X,Y),\qquad (\Lie_Ag)(X,Y)=g(TX,Y)+g(X,TY)=0 .
\]
This means that $g(X,Y)$ does not depend on $s$ and that its derivative with respect to
$t$ is $g(X,Y)$ itself. Consequently $g|_\D=e^tg_N$ for a Riemannian metric $g_N$ on $N$.
The same argument applies to the fundamental form. In fact, by \eqref{eq:LBomega} we have
$\Lie_A\Omega=0$, while $\Lie_B\Omega$ coincides with $\Omega$ on $\D$, because
$d\alpha+\alpha\wedge\theta$ vanishes there. Hence $\Omega|_\D=e^t\omega_N$ for a
$2$-form $\omega_N$ on $N$. Since $J|_\D$ is determined by $g|_\D$ and $\Omega|_\D$, which
are both multiplied by the same factor $e^t$, it is the lift of an almost complex structure
$J_N$ on $N$ such that $\omega_N=g_N(\cdot,J_N\cdot)$. Finally, restricting
$d\Omega=\theta\wedge\Omega$ to a submanifold on which $t$ and $s$ are constant we get
$d\omega_N=0$, so $(N,J_N,g_N)$ is almost K\"ahler. As $JB=A$ and $JA=-B$, the structure of
$M$ is that of \eqref{eq:warpmetric}.

\textup{(ii)} Conversely, put $\omega_N=g_N(\cdot,J_N\cdot)$. We have
$\Omega=\alpha\wedge dt+e^t\omega_N$. Thus
$d\Omega=dt\wedge\Omega$ since $d\alpha=c\alpha\wedge dt$.
If $X,Y$ are lifts of vector fields on $N$, the Koszul formula gives
\begin{align}
 &\nabla_BB=\nabla_BA=0,\quad
 \nabla_AB=-cA,\quad\nabla_AA=cB,\nonumber\\
 &\nabla_XB=\nabla_BX=\tfrac12X,\quad
 \nabla_AX=\nabla_XA=0,\nonumber\\
 &\nabla_XY=\nabla^N_XY-\tfrac12g(X,Y)B.
 \label{eq:warpconn}
\end{align}
These formulas prove the assertions about $S,T$. Direct Lie
differentiation gives $hA=cA$, $hB=-cB$ and $h|_{TN}=0$.
The only possibly nonzero values of $R(\cdot,\cdot)A$ on the splitting
$TM=TN\oplus\R A\oplus\R B$ are
\[
 R(X,A)A=\tfrac c2 X,\qquad R(B,A)A=-c^2B.
\]
They verify the full nullity equation \eqref{eq:nullity} with the stated parameters.
The Nijenhuis tensor vanishes whenever one argument is $A$ or $B$.
On two lifted fields tangent to $N$ it equals $N_{J_N}$.
As for completeness, a curve of finite length has bounded
$t$, and on any bounded $t$-interval the metric is uniformly equivalent
to the complete product metric.
\end{proof}

\subsection{The locally symmetric product}
It remains to consider case \eqref{eq:two}. We first construct a complete model, and
then we prove that every LCAK $(\kappa,\mu)$-space in this case is locally isomorphic
to it.

\begin{proposition}\label{thm:product}
For each $n\ge1$, the complete Riemannian product $\HH^{n+2}(-4)\times\Sphere^n(1)$ admits
an LCAK structure with unit Lee form satisfying \eqref{eq:nullity} with
$(\kappa,\mu)=(-2,-2)$. The Lee and the anti-Lee vector fields are not parallel, and $J$ is
not integrable. The eigenvalues of $h$ are $-2$, $2$, $-1$ and $1$. The first two are
simple, with eigenvectors $A$ and $B$, respectively. The other two have multiplicity $n$,
and their eigenbundles are $T\Sphere^n$ and $J(T\Sphere^n)$, respectively.
\end{proposition}

\begin{proof}
On $M=\R\times\R^{n+1}\times\Sphere^n$, with coordinates $(t,z,u)$, we consider the metric
\[
 g=dt^2+e^{4t}|dz|^2+g_{\Sphere^n}.
\]
The first two terms give the complete hyperbolic metric of constant curvature $-4$, so $g$ is the
product metric in the statement. We put
\[
 B=\partial_t,\qquad A=e^{-2t}\sum_i u_i\partial_{z_i},\qquad
 \theta=dt,\qquad \alpha=e^{2t}\sum_i u_i\,dz_i .
\]
Then $A$ and $B$ are orthonormal, with dual forms $\alpha$ and $\theta$. For a tangent
vector $(b,w,v)$, where $v$ is orthogonal to $u$, we define
\begin{equation}\label{eq:productJ}
 J(b,w,v)=\left(-e^{2t}\langle u,w\rangle,\;
 e^{-2t}(bu+v),\;-e^{2t}\bigl(w-\langle u,w\rangle u\bigr)\right).
\end{equation}
A direct substitution shows that $J^2=-I$, that $g(JX,JY)=g(X,Y)$ for all vector fields
$X,Y$ on $M$, and that $JB=A$. Thus $(J,g)$ is an almost Hermitian structure. The
fundamental form is $\Omega=\alpha\wedge\theta-\beta$, where
$\beta=e^{2t}\sum_i du_i\wedge dz_i$. Since
\[
 d\alpha=2\theta\wedge\alpha+\beta,\qquad d\beta=2\theta\wedge\beta ,
\]
we get $d\Omega=-\theta\wedge\beta=\theta\wedge\Omega$. Hence the structure is LCAK, with
unit Lee form $\theta$.
We now compute $h$. Let $V_-=T\Sphere^n$ and $V_+=J(T\Sphere^n)$. By \eqref{eq:productJ},
$V_+$ consists of the vectors $(0,w,0)$ with $w$ orthogonal to $u$, so that $\D=V_-\oplus V_+$. If
$X=(0,0,v)$ is a local vector field on $\Sphere^n$, then $JX=(0,e^{-2t}v,0)$, and the
brackets are
\[
 [B,A]=-2A,\quad [A,X]=-JX,\quad [A,JX]=0,\quad [B,X]=0,\quad [B,JX]=-2JX .
\]
From $h=\Lie_AJ$ it follows that
\[
 hA=-2A,\qquad hB=2B,\qquad hX=-X,\qquad h(JX)=JX ,
\]
which proves the assertion about the eigenvalues of $h$. The same brackets give
\begin{equation}\label{eq:productN}
 N_J(B,X)=-3X ,
\end{equation}
so $J$ is not integrable.
In order to verify \eqref{eq:nullity}, let $\Pi$ be the orthogonal projection onto the
tangent bundle of the hyperbolic factor. As $A$ is tangent to this factor, which has
curvature $-4$, we have
\[
 R(X,Y)A=-4\bigl(\alpha(Y)\,\Pi X-\alpha(X)\,\Pi Y\bigr)
\]
for all vector fields $X,Y$ on $M$. On the other hand, computing on $A$, $B$, $V_-$ and $V_+$ we
find
\[
 -2\PP-2h=-4\Pi+8\,\alpha\otimes A .
\]
When this expression is put in \eqref{eq:nullity}, the contributions of
$\alpha\otimes A$ cancel by skew-symmetry. Therefore \eqref{eq:nullity} holds with
$\kappa=\mu=-2$.
Finally, on the hyperbolic factor we have $\nabla_ZB=2(Z-\theta(Z)B)$. In particular
$\nabla_AB=2A$ and $\nabla_AA=-2B$, so neither $A$ nor $B$ is parallel.
\end{proof}

\begin{lemma}\label{lem:isometry}
In case \eqref{eq:two} we have $\nD_XH=0$ for every $X\in\Gamma(TM)$.
\end{lemma}
\begin{proof}
By Proposition~\ref{prop:alternative} we have $\nD_AH=\nD_BH=0$, so we may assume
$X\in\Gamma(\D)$. Let $V_\pm=\ker(H\mp I)$. Then $\D=V_-\oplus V_+$, and $J$ exchanges
$V_-$ and $V_+$. Since $K=\frac12J(I-H)$, we have $K=J$ on $V_-$ and $K=0$ on $V_+$. We
prove that
\begin{equation}\label{eq:Vplus}
 \nD_XW\in\Gamma(V_+)\qquad\text{for all }X\in\Gamma(\D),\ W\in\Gamma(V_+).
\end{equation}
This implies that $V_+$ and its orthogonal complement $V_-$ are preserved by $\nD_X$, and
hence that $\nD_XH=0$. To prove \eqref{eq:Vplus}, suppose first that $X\in\Gamma(V_+)$, and let $Y\in\Gamma(V_-)$. Since $KX=0$ and
$KY=JY$, \eqref{eq:Kcod} becomes
\begin{equation}\label{eq:Kcodmixed}
 \nD_X(JY)-K\nD_XY=-K\nD_YX .
\end{equation}
As $K$ takes values in $V_+$, also $\nD_X(JY)$ is a section of $V_+$. This is
\eqref{eq:Vplus}, because every section of $V_+$ is of the form $JY$.
It remains to consider the case $X\in\Gamma(V_-)$. We have to show that
\[
 \tau(X,Y,Z)=g(\nD_X(JY),Z)
\]
vanishes for all $X,Y,Z\in\Gamma(V_-)$. By \eqref{eq:Kcod} we have
$\nD_X(JY)-K\nD_XY=\nD_Y(JX)-K\nD_YX$, and taking the scalar product with $Z$ we see that
$\tau$ is symmetric in $X$ and $Y$. Next, we replace $X$ by $JX$ in \eqref{eq:Kcodmixed}
and we take the scalar product with $JZ$. Since $g(KV,JZ)=g(V,Z)$ for every
$V\in\Gamma(\D)$, we get
\[
 \tau(Y,X,Z)=-g(\nD_{JX}(JY),JZ)+g(\nD_{JX}Y,Z)=g\bigl(J(\nD_{JX}J)Y,Z\bigr).
\]
The endomorphisms $J$ and $\nD_{JX}J$ are skew-adjoint and anticommute, so their product
is skew-adjoint. Thus $\tau$ is skew-symmetric in its first and third arguments, and
symmetric in the first two. A trilinear form with these two properties is zero.
\end{proof}

\begin{proof}[Completion of the proof of Theorem~\ref{thm:A}]
It remains to prove that in case \eqref{eq:two} the manifold is locally isomorphic to the
model of Proposition~\ref{thm:product}. We have $p=0$, $c=-2$, $E=I+H$ and
$K=\frac12J(I-H)$, and $\nD H=0$ by Lemma~\ref{lem:isometry}. Let $V_\pm=\ker(H\mp I)$. By
\eqref{eq:charconn}, the covariant derivatives of $A$ and $B$ are
\begin{equation}\label{eq:STproduct}
\begin{array}{llll}
 \nabla_AA=-2B,&\nabla_BA=0,&\nabla_XA=JX,&\nabla_WA=0,\\
 \nabla_AB=2A,&\nabla_BB=0,&\nabla_XB=0,&\nabla_WB=2W,
\end{array}
\end{equation}
for $X\in\Gamma(V_-)$ and $W\in\Gamma(V_+)$.
We first show that $M$ splits. Since $\nD H=0$, the bundle $V_-$ is preserved by $\nD$.
Moreover, by \eqref{eq:STproduct} the covariant derivatives of $A$ and $B$ are orthogonal
to $V_-$, so $V_-$ is parallel with respect to $\nabla$, and so is its orthogonal
complement $V_+\oplus\V$. Hence $M$ is locally a Riemannian product $N\times L$ with
$TN=V_-$ and $TL=V_+\oplus\V$, where $\dim N=n$ and $\dim L=n+2$.
Next we determine the metric of $L$. The vector field $B$ is tangent to $L$ and parallel
in the directions of $N$, so it is a vector field on $L$. By \eqref{eq:STproduct} it
satisfies
\[
 \nabla_ZB=2\bigl(Z-\theta(Z)B\bigr)\qquad\text{for all }Z\in\Gamma(TL).
\]
Writing $\theta=dt$, we get $\Lie_Bg_L=4(g_L-dt^2)$. Therefore $L$ is locally
$I\times P$, where $I$ is an interval and $P$ is a manifold of dimension $n+1$, with
$B=\partial_t$ and
\[
 g_L=dt^2+e^{4t}g_P .
\]
We now consider $A$, which is tangent to $L$ but depends also on the point of $N$. We fix
$q\in N$ and regard $A(q,\cdot)$ as a vector field on $L$. It is orthogonal to $B$, hence
tangent to the hypersurfaces $\{t\}\times P$. As $\nabla_BA=0$ and $\nabla_AB=2A$, we have
$[\partial_t,A]=-2A$, that is,
\[
 A(q,t,z)=e^{-2t}a_q(z),
\]
where $a_q$ is a vector field on $P$, of unit length with respect to $g_P$. By
\eqref{eq:STproduct}, $\nabla_ZA=-2\alpha(Z)B$ for $Z$ tangent to $\{t\}\times P$. The
component of this equation tangent to $\{t\}\times P$ says that $a_q$ is parallel for the
Levi-Civita connection of $g_P$.
We use the fields $a_q$ to identify $N$ with an open subset of a sphere and to show that
$P$ is flat. Let $z_0\in P$ be a fixed point, and consider the map
\[
 F:N\longrightarrow T_{z_0}P,\qquad F(q)=a_q(z_0),
\]
with values in the unit sphere of $(T_{z_0}P,g_P)$. Fix $t_0\in I$.
Since $\nabla_vA=Jv$ for $v\in T_qN$, the product connection gives
$dF_q(v)=e^{2t_0}(Jv)_{(q,t_0,z_0)}$, using the identification with
$T_{z_0}P$. Hence $|dF_q(v)|_{g_P}=|Jv|_g=|v|_g$.
Thus $F$ is a local isometry into the unit sphere, which also has dimension $n$, so
its image is an open subset of the sphere. In particular there are $n+1$ points
$q_0,\dots,q_n$ of $N$ such that the vectors $a_{q_i}(z_0)$ are linearly independent. The
corresponding vector fields $a_{q_i}$ form a parallel frame on $P$, and hence $g_P$ is
flat.
We can therefore choose Euclidean coordinates $z=(z_1,\dots,z_{n+1})$ on $P$, which
identify $T_{z_0}P$ with $\R^{n+1}$, and use $F$ to identify $N$ with an open subset of
$\Sphere^n$. The vector field $a_q$, being parallel, has constant components, equal to the
coordinates $u=(u_1,\dots,u_{n+1})$ of $F(q)$. Consequently
\[
 g=dt^2+e^{4t}|dz|^2+g_{\Sphere^n},\qquad \theta=dt,\qquad
 A=e^{-2t}\sum_i u_i\partial_{z_i},
\]
as in Proposition~\ref{thm:product}. Finally, $J$ is determined by $JB=A$, by
$Jv=\nabla_vA=e^{-2t}\sum_iv_i\partial_{z_i}$ for $v\in T\Sphere^n$, and by $J^2=-I$. These
are the relations that define \eqref{eq:productJ}, so $M$ is locally isomorphic to the
model. This completes the proof of the theorem.
\end{proof}

Table~\ref{tab:models} collects the main data of the four models. The last column
follows from $\operatorname{div}B=\tr S=\tr E-c$. In all cases $H$ has constant
eigenvalues.

\begin{table}[ht]
\centering
\small
\renewcommand{\arraystretch}{1.25}
\begin{tabular}{@{}cccccccc@{}}
\toprule
Model & $\kappa$ & $\mu$ & $c$ & $H$ & $E$ & $K$ & $\operatorname{div}B$ \\
\midrule
(i) & $\le\frac14$ & $\ne0$ & $0$ & $H^2=(1-4\kappa)I$ & $0$ & $-\frac12J(I+H)$ & $0$\\
(ii) & $0$ & $\ne0$ & $0$ & $H^3=H$ & $EH=0$, $E^+=\frac12I$ on $\ker H$ & $-JP_+$ & $\ell$\\
(iii) & $\mu/2$ & $\ne0$ & $\mu$ & $0$ & $\frac12I$ & $0$ & $n-\mu$\\
(iv) & $-2$ & $-2$ & $-2$ & $H^2=I$ & $I+H$ & $\frac12J(I-H)$ & $2(n+1)$\\
\bottomrule
\end{tabular}
\caption{\footnotesize The four models of Theorem~\ref{thm:A}. In (ii), $P_+$ is the
orthogonal projection onto $\ker(H-I)$ and $2\ell=\operatorname{rank}(\ker H)>0$.}
\label{tab:models}
\end{table}

\section{Geometric properties of LCAK
\texorpdfstring{$(\kappa,\mu)$}{(kappa,mu)}-spaces}\label{sec:consequences}

We first assume $\mu\ne0$ and use Theorem~\ref{thm:A} to compute the derivatives
of $h$ and the Ricci tensor. We return to arbitrary $\mu$ at the end of the
section, where we consider the LCK setting.

By Proposition~\ref{prop:alternative} the derivatives of $H$ along the characteristic
foliation are $\nD_BH=0$ and
\[
 \nD_AH=
 \begin{cases}
 -2\mu JH&\text{in models \textup{(i)} and \textup{(ii)}},\\
 0&\text{in models \textup{(iii)} and \textup{(iv)}}.
 \end{cases}
\]
We now show that $H$ is parallel in the transverse directions, and we compute the
covariant derivative and the Lie derivative along $A$ of the whole tensor $h$.

\begin{theorem}\label{thm:derivative}
For all vector fields $X,Y$ on $M$ one has
\begin{equation}\label{eq:derivh}
 (\nabla_Xh)Y=\alpha(X)(\nD_AH)\PP Y+\alpha(Y)u_X-\theta(Y)v_X
 +g(u_X,\PP Y)A-g(v_X,\PP Y)B,
\end{equation}
where $u_X=(cI-h)\nabla_XA$ and $v_X=(cI+h)\nabla_XB$. In particular $\nabla_Bh=0$ and
\begin{equation}\label{eq:derivH}
 \nD_XH=0\qquad\text{for all }X\in\Gamma(\D).
\end{equation}
The Lie derivative of $h$ along $A$ is given by $(\Lie_Ah)A=0$, $(\Lie_Ah)B=2c^2A$ and
\[
 (\Lie_Ah)|_\D=
 \begin{cases}
 J\bigl(H^2+(1-2\mu)H\bigr)&\text{in models \textup{(i)} and \textup{(ii)}},\\
 0&\text{in model \textup{(iii)}},\\
 J(I-H)&\text{in model \textup{(iv)}}.
 \end{cases}
\]
\end{theorem}
\begin{proof}
We first prove \eqref{eq:derivH}. In model \textup{(ii)} it was proved in
Section~\ref{sec:models},  in model \textup{(iii)} we have $H=0$, and in model \textup{(iv)}
it is Lemma~\ref{lem:isometry}. In model \textup{(i)} we have $H^2=(1-4\kappa)I$, and we may
assume $H\ne0$. Since $c=0$, the trilinear form $g((\nD_XH)Y,Z)$ on $\D$ is totally
symmetric by \eqref{eq:cod}, and it vanishes if $Y$ and $Z$ belong to the same eigenbundle,
because the eigenvalues of $H$ are constant. By trilinearity it suffices to take
each argument in an eigenbundle. As there are only two eigenbundles, two
arguments must then lie in the same one, so the form vanishes.
Since $\nD_BH=0$, it follows that $\nD_XH=\alpha(X)\nD_AH$ for every vector field $X$. This
gives the component of $(\nabla_Xh)Y$ in $\D$ for $Y\in\Gamma(\D)$. Moreover, as $c$ is
constant, differentiating $hA=cA$ and $hB=-cB$ we get $(\nabla_Xh)A=u_X$ and
$(\nabla_Xh)B=-v_X$. The other components of $(\nabla_Xh)Y$ are then determined by the
self-adjointness of $\nabla_Xh$, and we obtain \eqref{eq:derivh}. For $X=B$ all the terms
vanish, because $\nabla_BA=\nabla_BB=0$.
The values of $\Lie_Ah$ on $A$ and $B$ follow from \eqref{eq:c}. On $\D$ we have $\Lie_Ah=\nD_AH+[H,K]$, and the formula follows by inserting the values of
$\nD_AH$ and $K$ given by Proposition~\ref{prop:alternative}.
\end{proof}

\begin{corollary}\label{cor:eigen}
Let $\D_\lambda=\ker(H-\lambda I)$ be the eigenbundle of an eigenvalue $\lambda$ of $H$.
\begin{enumerate}
\item If $\lambda\ne0$, then $\D_\lambda$ is involutive. Its leaves are totally geodesic,
except for $\lambda=1$ in model \textup{(iv)}, where they are flat and totally umbilical,
with second fundamental form $-2g\otimes B$.
\item If $\lambda=0$, then $\D_0$ is involutive if and only if $M$ is not Vaisman. If
$M$ is Vaisman, then $\D_0=\D$.
\end{enumerate}
\end{corollary}
\begin{proof}
Let $X,Y\in\Gamma(\D_\lambda)$. By \eqref{eq:derivH} the component of $\nabla_XY$ in $\D$
belongs to $\D_\lambda$, so that
\begin{equation}\label{eq:eigenII}
 \nabla_XY=\nD_XY-g(KX,Y)A-g(EX,Y)B,\qquad \nD_XY\in\Gamma(\D_\lambda).
\end{equation}
Suppose that $\lambda\ne0$. As $K$ anticommutes with $H$, it maps $\D_\lambda$ into
$\D_{-\lambda}$, and hence $g(KX,Y)=0$. Since $E$ is self-adjoint, $[X,Y]$ belongs to
$\D_\lambda$, and the second fundamental form of the leaves is $-g(EX,Y)B$. By
Proposition~\ref{prop:alternative}, $E$ vanishes on $\D_\lambda$ in all cases, except for
$\lambda=1$ in model \textup{(iv)}, where $E=2I$. In this case the leaves are flat, because
in the coordinates of Proposition~\ref{thm:product} they are obtained by fixing $t$ and $u$
and varying $z$ in an affine subspace orthogonal to $u$.
Suppose now that $\lambda=0$. In models \textup{(ii)} and \textup{(iii)} we have $K=0$ on
$\ker H$, so $\D_0$ is involutive by \eqref{eq:eigenII}. In model \textup{(iv)} zero is not
an eigenvalue, and in model \textup{(i)} it is an eigenvalue only if $\kappa=1/4$, that is,
if $M$ is Vaisman. Then $H=0$, $\D_0=\D$ and $K=-\frac12J$, so the component of $[X,Y]$
along $A$ is $g(JX,Y)$, which is not identically zero.
\end{proof}

\begin{remark}
The tensor $h$ is parallel if and only if it is zero. In fact, if $\nabla h=0$, then
$0=(\nabla_Ah)B=-(cI+h)\nabla_AB=2c^2A$, so $c=0$. Then
$0=\nD_AH=-2\mu JH$ gives $H=0$, because $\mu\ne0$, and hence $h=0$. This happens exactly
when $M$ is Vaisman or $A$ is parallel, that is, in model \textup{(i)} with $\kappa=1/4$
and in model \textup{(ii)} with $m=0$.
\end{remark}

We now consider the Ricci tensor. Two of its components can be computed for every LCAK
$(\kappa,\mu)$-space, also when $\mu=0$. Indeed, taking the trace of \eqref{eq:nullity} and
of the identity $R(X,B)B=-(\nabla_BS)X-S^2X$ we get, respectively,
\begin{equation}\label{eq:RicAgen}
 \Ric(A,X)=2n\kappa\,\alpha(X)-\mu\,g(hA,X),\qquad
 \Ric(B,B)=-B(\operatorname{div}B)-\|S\|^2 .
\end{equation}
If $\mu\ne0$, then $hA=cA$, and $\operatorname{div}B$ is constant by
Table~\ref{tab:models}. Hence
\begin{equation}\label{eq:RicA}
 \Ric(A,\cdot)=(2n\kappa-\mu c)\alpha,\qquad \Ric(B,B)=-\|S\|^2 .
\end{equation}
The remaining components depend on the model. In particular, in the warped
case the Ricci tensor of the fibre enters the answer directly.

\smallskip\noindent\emph{Model \textup{(i)}.}
For $\kappa=1/4$ the contact factor is an arbitrary Sasakian manifold, so its
Ricci tensor is not determined by the parameters. For $\kappa<1/4$ the Ricci
tensor of the contact factor is known
\cite{BKP1995,Boeckx1999,LoiudiceLotta2019}, and after the rescaling of
Theorem~\ref{thm:contact} we obtain
\begin{equation}\label{eq:parallelRic}
 \Ric=q(g-\theta\otimes\theta)+(2n\kappa-q)\,\alpha\otimes\alpha+r\,g(h\cdot,\cdot),
\end{equation}
where $q=\frac{n-1}2-n\mu$ and $r=\frac{n-1}2+\mu$.

\smallskip\noindent\emph{Model \textup{(ii)}.}
Here $M$ is locally the Riemannian product of $C$ and $P=I\times N$. For $m\ge1$ the Ricci
tensor of $C$ is the restriction to $C$ of \eqref{eq:parallelRic}, with $m$ in place of $n$
and $\kappa=0$, while for $m=0$ it is zero. On $P$, let $g^t=e^tg_{N,t}$ be the metric of
the hypersurface $\{t\}\times N$, whose second fundamental form is $-g(EX,Y)B$. Since
$\tr E=\ell$ is constant, the Gauss, Codazzi and Riccati equations yield
\begin{gather*}
 \Ric(X,Y)=\Ric_{g^t}(X,Y)-g\bigl((\nD_BE+\ell E)X,Y\bigr),\\
\Ric(X,B)=g(\operatorname{div}_{g^t}E,X),\quad \Ric(B,B)=-\|E\|^2
\end{gather*}
for $X,Y$ tangent to $N$. Here $\operatorname{div}_{g^t}E
=\sum_i(\nabla^{g^t}_{e_i}E)e_i$ in a $g^t$-orthonormal frame of $TN$.

\smallskip\noindent\emph{Model \textup{(iii)}.}
From \eqref{eq:warpconn} we get the following formulas for the curvature tensor
\cite{BishopONeill1969}, where $X,Y,Z$ are tangent to $N$:
\begin{gather}
\nonumber
 R(X,Y)Z=R^N(X,Y)Z-\tfrac14\bigl(g(Y,Z)X-g(X,Z)Y\bigr),\\
 R(X,A)A=\tfrac c2X, \quad R(X,B)B=-\tfrac14X, \label{eq:warpcurv}\\
 R(X,A)Y=-\tfrac c2g(X,Y)A,   \quad R(X,B)Y=\tfrac14g(X,Y)B, \nonumber\\
 R(A,B)A=c^2B, \quad R(A,B)B=-c^2A . \nonumber
\end{gather}
Consequently $A$, $B$ and $TN$ are mutually orthogonal with respect to the Ricci tensor,
and
\begin{equation}\label{eq:warpRic}
 \Ric(A,A)=nc-c^2,\qquad \Ric(B,B)=-\tfrac n2-c^2,\qquad
 \Ric|_{TN}=\Ric_N+\tfrac{c-n}2\,g|_{TN}.
\end{equation}
Here $\Ric_N$ is the Ricci tensor of $g_N$, which is also that of $e^tg_N$ for every fixed
$t$.

\smallskip\noindent\emph{Model \textup{(iv)}.}
From the product decomposition we get
\begin{equation}\label{eq:prodRic}
 \Ric=-4(n+1)\,g_{\HH^{n+2}}+(n-1)\,g_{\Sphere^n}.
\end{equation}

\begin{corollary}\label{cor:einstein}
An LCAK $(\kappa,\mu)$-space with $\mu\ne0$ is an Einstein manifold if and only if it is of
type \textup{(iii)} with $c=\mu=-1/2$, $\kappa=-1/4$ and Ricci-flat fibre $N$. In this case
the Einstein constant is $-(2n+1)/4$. Moreover, the sectional curvature is constant if and
only if $N$ is also flat, and then it is equal to $-1/4$.
\end{corollary}
\begin{proof}
We examine the four models. In model \textup{(i)} the vector field $B$ is parallel, so
$\Ric(B,B)=0$, and an Einstein metric would be Ricci-flat. Then $\kappa=0$ by
\eqref{eq:RicA}, and we can apply \eqref{eq:parallelRic}. It gives the eigenvalue
$q-r=-(n+1)\mu$ on $\ker(H+I)$, which is not zero. In model \textup{(ii)} we have
$\Ric(A,A)=0$ and $\Ric(B,B)=-\|S\|^2<0$ by \eqref{eq:RicA}. In model \textup{(iv)} the
two coefficients in \eqref{eq:prodRic} are different. Hence none of these metrics is
Einstein.
In model \textup{(iii)}, comparing $\Ric(A,A)$ with $\Ric(B,B)$ in \eqref{eq:warpRic} we get
$c=-1/2$. For this value of $c$ both are equal to $-(2n+1)/4$, and
$\Ric|_{TN}=\Ric_N-\frac{2n+1}4\,g|_{TN}$. Therefore the metric is Einstein if and only if
$\Ric_N=0$. Finally, a metric with constant sectional curvature is Einstein, and for
$c=-1/2$ the formulas in \eqref{eq:warpcurv} show that the curvature is costant, equal to
$-1/4$, if and only if $R^N=0$.
\end{proof}

The next two examples illustrate different features of the noncommuting
models. In \textup{(iii)} completeness still allows a nonintegrable
almost complex structure. In \textup{(iv)} we construct a quotient with
nonexact Lee form and invertible $H$.

\begin{example}
On $N=\R^4$, with coordinates $(u,v,x,y)$, we consider for a constant $b\ne0$ the metric
and the $2$-form
\[
 g_N=e^{2bx}du^2+e^{-2bx}dv^2+dx^2+dy^2,\qquad
 \omega_N=du\wedge dv+dx\wedge dy .
\]
The metric is complete, because it is a left-invariant metric on the Lie group
$\mathrm{Sol}^3\times\R$. The form $\omega_N$ is closed, and
$\omega_N=g_N(\cdot,J_N\cdot)$, where $J_N$ is the almost complex structure given by
\[
 J_N\partial_u=-e^{2bx}\partial_v,\quad
 J_N\partial_v=e^{-2bx}\partial_u,\quad
 J_N\partial_x=-\partial_y,\quad
 J_N\partial_y=\partial_x .
\]
Thus $N$ is almost K\"ahler, but it is not K\"ahler, since
$N_{J_N}(\partial_u,\partial_x)=-2b\,\partial_u\ne0$. By Proposition~\ref{thm:warped} we
obtain, for every $c\ne0$, a complete LCAK $(\kappa,\mu)$-space of dimension six in which
$J$ is not integrable and neither $A$ nor $B$ is parallel. Replacing $N$ by
$N\times\mathbb C^k$ we get examples in all higher even dimensions.
\end{example}

\begin{example}\label{rev:cyclic}
Let $T>0$. By \eqref{eq:productJ}, the transformation
\[
 (t,z,u)\longmapsto(t+T,e^{-2T}z,u)
\]
of the model of Proposition~\ref{thm:product} is an isometry that preserves $J$ and $B$. It
generates an infinite cyclic group, which acts freely and properly discontinuously, so the
quotient is a complete LCAK $(-2,-2)$-space with $H^2=I$. Its Lee form is not exact, because
the image of the curve $t\mapsto(t,0,u)$, $0\le t\le T$, is closed and the integral of
$\theta$ along it is $T$.
\end{example}

We now turn to the LCK case and allow $\mu$ to vanish.
The next proposition explains why the local classification for
$\mu\ne0$ suffices here as well.

\begin{proposition}\label{prop:LCKzero}
Let $M$ be an LCK manifold satisfying \eqref{eq:nullity} with $\mu=0$. Then $h=0$. In
particular $M$ satisfies \eqref{eq:nullity} for every value of $\mu$.
\end{proposition}
\begin{proof}
By Lemma~\ref{lem:intrinsic} with $Q=0$ we have $\nabla_AJ=\nabla_BJ=0$, $\nabla_BA=0$ and
\begin{equation}\label{eq:LCKT}
 T=J(S-\tfrac12\PP),\qquad h=-(S+JSJ).
\end{equation}
Locally $\theta=df$ and $\widetilde g=e^{-f}g$ is K\"ahler, so its curvature tensor
$\widetilde R$ satisfies $\widetilde R(X,Y)J=J\widetilde R(X,Y)$. Moreover
\begin{equation}\label{eq:Rtilde}
 \widetilde R(X,Y)Z=R(X,Y)Z+g(Y,Z)\Lambda X-g(X,Z)\Lambda Y+g(\Lambda Y,Z)X-g(\Lambda X,Z)Y,
\end{equation}
where $\Lambda=\frac12S+\frac14\theta\otimes B-\frac18I$. Since $\mu=0$,
\eqref{eq:nullity} gives $g(R(Y,Z)A,B)=0$ for all $Y,Z$. Thus
$R(B,A)=0$ by \eqref{eq:pairsym}. For $X\in\Gamma(\D)$ we also have
$R(X,B)A=0$, so the first Bianchi identity gives $R(X,A)B=0$.
We write $SA=aA+u$ with $u\in\Gamma(\D)$. From \eqref{eq:Rtilde} we get
$\widetilde R(B,A)B=-\frac12SA$ and $\widetilde R(B,A)A=\frac12aB$. As $A=JB$, the second
vector is the image under $J$ of the first one, and hence $u=0$. In the same way, for
$X\in\Gamma(\D)$ we get $\widetilde R(X,A)B=0$, so that $\widetilde R(X,A)A=0$. By
\eqref{eq:Rtilde} and $R(X,A)A=\kappa X$, the component of this identity in $\D$ is
\[
 E=sI,\qquad s=\tfrac12-2\kappa-a .
\]
In particular $E$ commutes with $J$, and \eqref{eq:LCKT} gives $H=0$, $hA=-aA$, $hB=aB$ and
$K=(s-\frac12)J$.
It remains to prove that $a=0$. Computing $R(A,B)B$ and, for $X\in\Gamma(\D)$, the component
of $R(X,A)B$ in $\D$, which are both zero, we find
\[
 B(a)=-a^2,\qquad A(s)I=-(s-a)(s-\tfrac12)J .
\]
The second equality implies $(s-a)(s-\frac12)=0$, because $I$ and $J$ are linearly
independent. Since $s+a$ is constant, $a$ takes at most two values. Thus $a$ is constant,
and the first equality gives $a=0$.
\end{proof}

\begin{theorem}\label{thm:LCK_classification}
Let $M$ be an LCK manifold satisfying \eqref{eq:nullity}, where $\kappa$ and $\mu$ are
arbitrary. Then one of the following cases occurs.
\begin{enumerate}
\item $M$ is Vaisman, $\kappa=1/4$ and $\mu$ is arbitrary.
\item $\kappa=0$, $\mu$ is arbitrary, and $M$ is locally isomorphic to
\eqref{eq:warpmetric} with $c=0$ and K\"ahler fibre $N$.
\item $\mu=2\kappa\ne0$, and $M$ is locally the model \eqref{eq:warpmetric}, with $c=\mu$ and $N$ a
K\"ahler manifold.
\end{enumerate}
Moreover $h=0$ in the first two cases.
\end{theorem}
\begin{proof}
If $\mu=0$, then $h=0$ by Proposition~\ref{prop:LCKzero}, and we can replace $\mu$ by any
nonzero number. Hence we may assume $\mu\ne0$, and $M$ is locally one of the models of
Theorem~\ref{thm:A}. On $\D$, \eqref{eq:LCKT} gives $H=-(E+JEJ)=-2E^-$. In model
\textup{(iv)} we have $E^-=H$, and thus $H=0$, which contradicts $H^2=I$. In models \textup{(i)} and
\textup{(ii)} we have $EH=0$, whose part commuting with $J$ is $E^-H=0$, and hence $H=0$. In
model \textup{(i)} this means that $\kappa=1/4$ and $M$ is Vaisman. In model \textup{(ii)}
it means that $m=0$ and $E=\frac12I$, so $S$ and $T$ are given by \eqref{eq:warpS} with
$c=0$. The assertions about $N$ in the last two cases follow from
Proposition~\ref{thm:warped}. Finally, model \textup{(iii)} has $hA=cA\ne0$, so it does not
occur if the original value of $\mu$ is zero.
\end{proof}

\begin{example}\label{rev:eguchi}
By Corollary~\ref{cor:einstein}, a complete Ricci-flat K\"ahler manifold $N$ gives a complete
Einstein LCK manifold with metric $dt^2+e^t(ds^2+g_N)$ and $(\kappa,\mu)=(-1/4,-1/2)$. For
instance, we can take $N=T^*\mathbb{CP}^1\times\mathbb C^{n-2}$, $n\ge2$, where the first
factor carries the Eguchi--Hanson metric \cite{Lye2025}. Since $N$ is not flat, the
sectional curvature of $M$ is not constant.
\end{example}

\section{The case \texorpdfstring{$\mu=0$}{mu=0}}\label{sec:zero}
In this section we assume $\mu=0$, so that the nullity condition becomes
\begin{equation}\label{td:eq:mu0}
 R(X,Y)A=\kappa\bigl(\alpha(Y)\PP X-\alpha(X)\PP Y\bigr).
\end{equation}
The main difference with respect to the case $\mu\ne0$ is that $h$ does not appear in
\eqref{td:eq:mu0}. Hence we do not know whether $h$ preserves $\D$, and $H$ is only the
compression $\PP h|_\D$ considered in Section~\ref{sec:general}. We put
\[
 c=g(hA,A),\qquad v=\PP hA .
\]
Since $[A,B]=-hA$ is orthogonal to $B$, because $\theta$ is closed, and $hB=JhA$, we have
\begin{equation}\label{td:eq:mu0blocks}
 hA=cA+v,\qquad hB=-cB+Jv,\qquad [A,B]=-cA-v .
\end{equation}
Hence the distribution $\V=\Span\{A,B\}$ is integrable if and only if $v=0$, and this
is equivalent to the fact that $h$ preserves $\D$. For $\mu\ne0$ this is always true, whereas
for $\mu=0$ it can fail, as we shall see in Theorem~\ref{td:thm:hyperbolic}.

\subsection{Complete manifolds with \texorpdfstring{$\V$}{V} integrable}

\begin{theorem}\label{thm:completezero}
Let $M$ be a complete LCAK $(\kappa,0)$-space such that $\V$ is integrable. Then $[A,B]=0$,
the foliation $\V$ is totally geodesic and $\operatorname{div}B\ge0$, where the equality
holds at a point only if $S=0$ at that point. Moreover:
\begin{enumerate}
\item if $\kappa\ne0$, then the Lee form is parallel;
\item if $\kappa=0$, then $\nabla_AJ=\nabla_BJ=0$, $K^2=0$ and the eigenvalues of $H$ belong
to $[-1,1]$.
\end{enumerate}
\end{theorem}

\begin{proof}
Since $v=0$, we have $hA=cA$, $hB=-cB$ and $[A,B]=-cA$, as in \eqref{eq:c}. The formulas in
\eqref{eq:charconn} and Lemma~\ref{lem:riccati} depend only on these identities and on the
nullity condition, so they hold also for $\mu=0$, with $G=\kappa I-cE$. The same is true for
\eqref{eq:Ksym} and Lemma~\ref{lem:Jleaves}. In the proof of Lemma~\ref{lem:bianchi},
\eqref{eq:W} still holds, but for $Y=B$ its $B$-component no longer gives
$X(c)=0$ for $X\in\D$. We shall use completeness to recover the vanishing of $p$.

\smallskip\noindent\emph{Step 1: at the points where $p\ne0$ we have $A(c)=0$ and}
\begin{equation}\label{eq:chip}
 cEp=(\kappa-w)p .
\end{equation}
By \eqref{eq:p} we have $A(w)=0$ and $B(w)=4cw$, while $[A,B]=-cA$. Hence
\[
 0=[A,B](w)=A(B(w))-B(A(w))=4A(c)w ,
\]
and $A(c)=0$ where $w\ne0$. We now differentiate along $A$ the identity $X(c)=-2g(KX,p)$ of
\eqref{eq:dc}, where $X\in\Gamma(\D)$. The left-hand side becomes
$A(X(c))=[A,X](c)$, because $A(c)=0$. Since $[A,X]$ is orthogonal to $B$ and its component in
$\D$ is $\nD_AX-KX$, this is equal to $-2g(K\nD_AX-K^2X,p)$. As $\nD_Ap=0$, the derivative of the
right-hand side is $-2g((\nD_AK)X+K\nD_AX,p)$. Comparing the two expressions we get
$(\nD_AK+K^2)^*p=0$, and by \eqref{eq:shape} this means that $Gp=wp$, which is
\eqref{eq:chip}.

\smallskip\noindent\emph{Step 2: $p=0$ and $c=0$. }
Suppose that $p\ne0$ at some point. Since $A$ and $B$ have unit length and $M$ is complete,
their flows are complete. Consider the integral curve of $B$ through this point. By
 \eqref{eq:p}, along it we have $B(c)=c^2-w$ and $B(w)=4cw$.
In particular $w$ stays positive. The function $\zeta=c+i\sqrt w$
satisfies $B(\zeta)=\zeta^2$. Hence
$\zeta(t)^{-1}=\zeta(0)^{-1}-t$ for all $t\in\R$, and there is a value of $t$ for which this
number is purely imaginary. At the corresponding point $x$ we have $c=0$ and $w\ne0$, and
\eqref{eq:chip} gives $w=\kappa$. In particular $\kappa>0$.
Consider now the integral curve of $A$ through $x$. By Step~1 and \eqref{eq:p}, along it
$c=0$, $w=\kappa$ and $p$ is parallel with respect to $\nD$, so that \eqref{eq:shape} becomes
$\nD_AK=-K^2-\kappa I+P$. In an orthonormal frame of $\D$, parallel along the curve and with
first vector $p/\sqrt\kappa$, let $Y(t)$ be the matrix such that $Y'=KY$ and $Y(0)=I$. Then
\[
 Y''=(P-\kappa I)Y,\qquad P-\kappa I=\operatorname{diag}(0,-\kappa,\dots,-\kappa).
\]
Therefore the first row of $Y(t)$ is an affine function of $t$, and the entries of the other
$2n-1$ rows are linear combinations of $\cos(\sqrt\kappa\,t)$ and $\sin(\sqrt\kappa\,t)$. At
$t_j=j\pi/\sqrt\kappa$, where $j=1,2$, the sines vanish and we get
\[
 \det Y(t_j)=(-1)^j\bigl(1+t_jK_{11}(0)\bigr).
\]
But $\det Y(t)=1$ for all $t$, because $2\tr K=\tr(K+K^*)=-\tr(JH)=0$. For $j=2$ this gives
$K_{11}(0)=0$, and then for $j=1$ we have a contradiction. Thus $p=0$ on $M$. Now
$B(c)=c^2$ on the whole integral curves of $B$, which are defined for all times, and hence
$c=0$.
We have proved that $[A,B]=0$ and that $\V$ is totally geodesic. Moreover, by
\eqref{eq:charconn}, $S$ vanishes on $\V$ and coincides with $E$ on $\D$.

\smallskip\noindent\emph{Step 3: the case $\kappa\ne0$. }
Equation \eqref{eq:W} was obtained without dividing by $\mu$, so it holds with $\mu=0$ and
$L=\kappa\PP$. For $X\in\Gamma(\D)$ and $Y=B$ it gives $\kappa EX=0$, because $c=0$. Hence
$E=0$, that is, $S=0$ and the Lee form is parallel.

\smallskip\noindent\emph{Step 4: the case $\kappa=0$. }
The equations in \eqref{eq:shape} are now
\begin{equation}\label{eq:shapezero}
 \nD_AK=-K^2,\qquad \nD_AE=-EK,\qquad \nD_BK=-KE .
\end{equation}
We consider again an integral curve of $A$ and a parallel orthonormal frame of $\D$ along
it, and we define $Y(t)$ as in Step~2. In this case $Y''=0$, so $Y(t)=I+tK(0)$, and
$\det Y(t)=1$ as before. In particular also the entries of $Y(t)^{-1}$ are polynomials in $t$.
Let $\phi_t$ be the flow of $A$. Since $\nabla_AA=0$ and $d\theta=0$,
Cartan's formula gives $\Lie_A\alpha=\Lie_A\theta=0$. Thus $d\phi_t$
preserves $\D$. For $X_0\in\D$ the variational field $X(t)=d\phi_t(X_0)$
satisfies $\nabla_AX=\nabla_XA=KX$, so $Y(t)$ represents $d\phi_t|_\D$
in our parallel frame. Since $\phi_t$ preserves $\Omega$ by \eqref{eq:LBomega},
we have $Y(t)^*J(t)Y(t)=J(0)$. Therefore
\[
 J(t)=(Y(t)^{-1})^*J(0)Y(t)^{-1}
\]
is a polynomial in $t$. As $J(t)$ is an orthogonal matrix, it is bounded, and so it is
constant. This proves that $\nD_AJ=0$, and by \eqref{eq:Jleaves} we have
\begin{equation}\label{eq:KJzero}
 \nD_BJ=0,\qquad KJ=-JK^* .
\end{equation}
Since $A$ and $B$ are parallel along the leaves of $\V$ and $\D$ is
preserved along them, we also have $\nabla_AJ=\nabla_BJ=0$ on $TM$.
The coefficient of $t^2$ in $(I+tK^*)J(I+tK)=J$ gives
$0=K^*JK=-JK^2$, that is,
$K^2=0$. Differentiating this equality along $B$, by \eqref{eq:shapezero} we get $KEK=0$.
Since $EK=-\nD_AE$ is self-adjoint and $(EK)^2=0$, we conclude that $EK=0$.
We now describe $E$ and $H$ by means of $N=JK$. By \eqref{eq:KJzero} the endomorphism $N$ is
self-adjoint and $JNJ=JK^*$, so $H=N+JNJ$ by \eqref{eq:Ksym}. Furthermore
$N(JNJ)=-JK^2J=0$, so the images of $N$ and $JNJ$ are orthogonal.
Since $JNJ=J(-N)J^{-1}$, the two operators have the same rank and opposite spectra.
Thus $\operatorname{rank}N\le n$, and the nonzero eigenvalues of $H$
are the numbers $\pm\lambda$ for nonzero eigenvalues $\lambda$ of $N$. Next,
\eqref{eq:JleavesB} can be written as
\begin{equation}\label{eq:Eplus}
 2E^+=I-N+JNJ .
\end{equation}
We apply this identity to the image of $N$. Since $EJN=-EK=0$, we have $2E^+N=EN$, and
therefore $EN=N-N^2$. By \eqref{eq:shapezero}
\[
 \nD_BN=-NE=N^2-N .
\]
Along an integral curve of $B$ we can choose a parallel frame in which $N$ is diagonal at one
point. Then it is diagonal at all points, and its entries satisfy $\lambda'=\lambda^2-\lambda$.
The solutions of this equation defined on the whole of $\R$ are $\lambda=0$ and
$\lambda(t)=(1+ae^t)^{-1}$, with $a\ge0$. Hence the eigenvalues of $N$ belong to $[0,1]$, and
those of $H$ to $[-1,1]$.
Finally, taking the trace of \eqref{eq:Eplus} we get
\[
 \operatorname{div}B=\tr E=\tr E^+=n-\tr N\ge0,
\]
because $N$ has at most $n$ nonzero eigenvalues, none of which exceeds $1$. If the equality
holds at a point, then $N$ has rank $n$ and $N^2=N$ at that point. In this case $EN=N-N^2=0$
and $EJN=0$, so $E$ vanishes on the image of $N$ and on that of $JN$. These two subspaces span
$\D$, and hence $E=0$ and $S=0$.
\end{proof}

\subsection{An example in which \texorpdfstring{$\V$}{V} is not integrable}
\label{td:sec:hyperbolic}
By Proposition~\ref{prop:parallelpluri}, if $\mu\ne0$ and the Lee form is parallel, then $\V$
is integrable and the structure is pluricanonical. The following example shows that for
$\mu=0$ this is no longer true, even if $M$ is complete.

\begin{theorem}\label{td:thm:hyperbolic}
For each real number $b\ne0$, the complete Riemannian product $\R\times\HH^3(-b^2)$ admits an
LCAK structure with unit parallel Lee form which satisfies \eqref{eq:nullity} with
$(\kappa,\mu)=(-b^2,0)$, but for which $\V$ is not integrable. In particular the structure is
not pluricanonical.
\end{theorem}
\begin{proof}
On $\R^4$ with coordinates $(t,r,x,y)$ we consider the metric
$g=dt^2+dr^2+e^{2br}(dx^2+dy^2)$, which is that of $\R\times\HH^3(-b^2)$. We put $f=-bt-r$ and
\[
 \alpha=e^{br}(\cos f\,dx+\sin f\,dy),\qquad \gamma=e^{br}(-\sin f\,dx+\cos f\,dy).
\]
Then $(dt,\alpha,dr,\gamma)$ is an orthonormal coframe. Let $(B,A,X_1,X_2)$ be the dual frame,
where $B=\partial_t$ and $X_1=\partial_r$, and let $J$ be the almost complex structure such
that $JB=A$ and $JX_1=X_2$. The fundamental form is
$\Omega=\alpha\wedge dt+\gamma\wedge dr$. From
\begin{equation}\label{td:eq:hyperh}
 d\alpha=b\,dr\wedge\alpha+df\wedge\gamma,\qquad d\gamma=b\,dr\wedge\gamma-df\wedge\alpha
\end{equation}
and $df=-b\,dt-dr$ it follows that $d\Omega=dt\wedge\Omega$. Hence the structure is LCAK with
Lee form $dt$, which is parallel and has unit length.
The vector field $A$ is tangent to the factor $\HH^3(-b^2)$, so
\[
 R(X,Y)A=-b^2\bigl(\alpha(Y)(X-\theta(X)B)-\alpha(X)(Y-\theta(Y)B)\bigr),
\]
and this is \eqref{td:eq:mu0} with $\kappa=-b^2$, since the terms in $\alpha(X)\alpha(Y)A$
cancel. Finally, by \eqref{td:eq:hyperh} we have $\gamma([A,B])=-d\gamma(A,B)=b\ne0$. Thus
$[A,B]$ is not a section of $\V$, and the structure is not pluricanonical by
\eqref{eq:pluribasic}.
\end{proof}

\section{\texorpdfstring{$\Sigma$}{Sigma}-homotheties}
By Theorem~\ref{thm:contact}, on an almost Vaisman manifold the tensors
\eqref{eq:contactscale} define a contact metric structure on each leaf of $\ker\theta$. We now
prove that, for LCAK $(\kappa,\mu)$-spaces, the converse is also true, for all values of
$\kappa$ and $\mu$. This is related to the following question. The $D$-homothetic deformations of contact
metric geometry map every contact metric $(\widehat\kappa,\widehat\mu)$-space to a space of the
same kind, in general with different parameters \cite{BKP1995}. Their counterpart on a Vaisman
manifold is the family of metrics
\begin{equation}\label{eq:sigmaa}
 g_a=ag+a(a-1)(\alpha\otimes\alpha+\theta\otimes\theta),\qquad a>0,
\end{equation}
which are again Vaisman, with the same complex structure and Lee form $a\theta$. Deformations of
this kind go back to Tsukada \cite{Tsukada1994} and Belgun \cite{Belgun2000} (see also
\cite{ABD2015}) and following \cite{AMP2026} we call them $\Sigma$-homotheties. It is natural to
ask whether they preserve the class of LCAK $(\kappa,\mu)$-spaces. In contact metric geometry this is true because the relation between $d\widehat\eta$ and the
fundamental $2$-form is part of the definition, and it is preserved by $D$-homothetic deformations. On an
LCAK manifold, instead, $d\alpha$ and $\Omega$ are in general unrelated on $\ker\theta$, and
$(J,g_a)$ may even fail to be an LCAK structure. We prove that the $\Sigma$-homotheties preserve
the class of LCAK $(\kappa,\mu)$-spaces if the manifold is almost Vaisman, and that in all the other
cases $g_a$, with $a\ne1$, is not an LCAK metric with Lee form $a\theta$.

\begin{theorem}\label{thm:levels}
For an LCAK $(\kappa,\mu)$-space $(M,J,g)$, with $\kappa$ and $\mu$ arbitrary, the following
conditions are equivalent.
\begin{enumerate}
\item $M$ is almost Vaisman.
\item The tensors \eqref{eq:contactscale} define a contact metric structure on each leaf of
$\ker\theta$.
\item For some $a>0$, $a\ne1$, $(J,g_a)$ is an LCAK structure with Lee form $a\theta$.
\end{enumerate}
In this case, for every $a>0$, $(M,J,g_a)$ is an almost Vaisman $(\kappa_a,\mu_a)$-space with
Lee form $a\theta$, where
\begin{equation}\label{eq:sigmaparam}
 1-4\kappa_a=\frac{1-4\kappa}{a^2},\qquad 1-2\mu_a=\frac{1-2\mu}{a}.
\end{equation}
\end{theorem}
\begin{proof}
The tensors in \eqref{eq:contactscale} always satisfy the algebraic conditions of a contact
metric structure. The remaining condition, \eqref{eq:contactconvention}, says that $d\alpha$
and $\Omega$ coincide on $\ker\theta$, that is,
\begin{equation}\label{eq:weaker}
 \theta\wedge(d\alpha-\Omega)=0 .
\end{equation}
On the other hand, the fundamental form of $(J,g_a)$ is
$\Omega_a=a\Omega+a(a-1)\alpha\wedge\theta$, and hence
\[
 d\Omega_a-a\theta\wedge\Omega_a=a(a-1)\,\theta\wedge(d\alpha-\Omega).
\]
Therefore each of the conditions (ii) and (iii) is equivalent to \eqref{eq:weaker}. By
\eqref{eq:pluriform} an almost Vaisman structure satisfies \eqref{eq:weaker} as well. It
remains to prove that \eqref{eq:weaker} implies (i).
Suppose first that $\mu\ne0$. On $\D$ we have $d\alpha(X,Y)=g((K-K^*)X,Y)$, so
\eqref{eq:weaker} gives $K-K^*=-J$. By \eqref{eq:Kfinal} we also have $K-K^*=J(2E^+-I)$, and
hence $E^+=0$. By Table~\ref{tab:models} this happens only in model (i), which is almost
Vaisman.
Suppose now that $\mu=0$. For $X\in\Gamma(\D)$, by \eqref{eq:weaker} and \eqref{eq:basicH} we
have
\[
 0=d\alpha(A,X)=g(\nabla_AA,X)=(\Lie_Ag)(X,A)=-g(Jv,X).
\]
Thus $v=0$ and, as in the proof of Theorem~\ref{thm:completezero}, we can use
\eqref{eq:charconn} and Lemmas~\ref{lem:riccati} and~\ref{lem:Jleaves}. Moreover $K-K^*=-J$ as above, and
\eqref{eq:JleavesB} becomes $\nD_BJ=-(EJ+JE)$. The left-hand side anticommutes with $J$ and
the right-hand side commutes with it, so both vanish. Consequently $E$ anticommutes with $J$,
and by \eqref{eq:Jleaves} and \eqref{eq:Ksplit}
\begin{equation}\label{eq:Kweak}
 \nD_AJ=\nD_BJ=0,\qquad K=-\tfrac12J(I+H).
\end{equation}
We claim that $p=0$. Otherwise, as in the proof of Proposition~\ref{prop:pzero}, there is a
nonempty open set on which $c\ne0$ and $w\ne0$. For $X\in\Gamma(\D)$ and $Y=B$, \eqref{eq:W}
and \eqref{eq:rb} give
\[
 c(\nD_BE+E^2+3P+\kappa I)=\kappa E .
\]
Since $E$ and $\nD_BE$ anticommute with $J$, the part of this identity that commutes with $J$
is $E^2+3P^++\kappa I=0$. We apply it to $p$ and take the scalar product with $p$. As
$P^+p=\frac12wp$, and $cEp=(\kappa-w)p$ by Step~1 of the proof of
Theorem~\ref{thm:completezero}, which does not use completeness, we obtain
\[
 (\kappa-w)^2+c^2\bigl(\kappa+\tfrac32w\bigr)=0 .
\]
We put $r=\sqrt w$. By \eqref{eq:p} we have $B(r)=2cr$ and $B(c)=c^2-r^2$, so the function
$(c^2+r^2)/r$ is constant along each integral curve of $B$. If $C$ is its value, then
$c^2=Cr-r^2$, and the previous equality becomes
\[
 (\kappa-r^2)^2+(Cr-r^2)\bigl(\kappa+\tfrac32r^2\bigr)=0 .
\]
This is a polynomial eqution for $r$ with constant coefficients, and the coefficient of $r^4$ is
$-\frac12$. Hence $r$ is constant along the curve. This contradicts $B(r)=2cr\ne0$, and the claim
is proved.
Since $p=0$, by \eqref{eq:shape} we have $\nD_BK=-KE$ and $\nD_AE=-(E+cI)K$. We insert
\eqref{eq:Kweak} in these equations and consider the parts that commute with $J$. The first
one gives $HE=0$, and then the second one gives $\frac12cJ=0$, that is, $c=0$. By
\eqref{eq:charconn} it follows that $d\alpha(B,\cdot)=0$, and together with \eqref{eq:weaker}
this yields $\Omega=d\alpha+\alpha\wedge\theta$. Thus the structure is pluricanonical, and it
is almost Vaisman by Theorem~\ref{thm:pluri_rigid}.
Finally, let $M$ be almost Vaisman. On the local product $N\times I$ of
Theorem~\ref{thm:contact}, the metric $g_a$ is the product of $a^2dt^2$ and of the metric
$ag_N+a(a-1)\alpha\otimes\alpha$. By \eqref{eq:contactscale} the contact metric structure which
corresponds to the latter is given by
\[
 \varphi,\qquad \tfrac1a\xi,\qquad a\widehat\eta,\qquad
 a\widehat g+a(a-1)\widehat\eta\otimes\widehat\eta,
\]
that is, by the $D$-homothetic deformation of parameter $a$. By \cite{BKP1995} it is a contact metric space
with parameters $(\widehat\kappa+a^2-1)/a^2$ and $(\widehat\mu+2a-2)/a$, where
$\widehat\kappa=4\kappa$ and $\widehat\mu=4\mu$. Dividing by $4$ we obtain
\eqref{eq:sigmaparam}.
\end{proof}

For $a\ne1$, a structure which is not almost Vaisman may still give rise to an
LCAK metric $g_a$ with a different Lee form. When $\mu\ne0$, the following
proposition determines exactly when the normalized metric again satisfies
a nullity condition.

\begin{proposition}\label{prop:sigmaother}
Let $M$ be an LCAK $(\kappa,\mu)$-space with $\mu\ne0$ which is not almost Vaisman, and let
$a>0$, $a\ne1$.
\begin{enumerate}
\item If $M$ is of type \textup{(iii)}, or of type \textup{(ii)} with $m=0$, then $(J,g_a)$ is
an LCAK structure with Lee form $\theta$. The metric $a^{-2}g_a$, for which $\theta$ has unit
length, is locally obtained from $g$ by replacing the metric of $N$ with its multiple by $1/a$,
and it satisfies \eqref{eq:nullity} with the same $\kappa$ and $\mu$.
\item In all the other cases no constant multiple of $g_a$ gives an LCAK
$(\kappa',\mu')$-space, whatever $\kappa'$ and $\mu'$ are.
\end{enumerate}
\end{proposition}
\begin{proof}
The fundamental form of $(J,g_a)$ satisfies
\begin{equation}\label{eq:dOmegaa}
 d\Omega_a=a\,\theta\wedge\Omega+a(a-1)\,\theta\wedge d\alpha .
\end{equation}
Since the leaves of $\V$ are totally geodesic, $d\alpha(A,\cdot)$ vanishes on $\D$. Moreover
$d\alpha(X,Y)=g((K-K^*)X,Y)$ on $\D$, and by Table~\ref{tab:models} the restriction of
$d\alpha$ to $\D$ is zero in type (iii) and in type (ii) with $m=0$, it is equal to $-\Omega$
in type (iv), whereas in type (ii) with $m>0$ it is equal to $\Omega$ on $\operatorname{im}H$
and to zero on $\ker H$.
In the first two cases \eqref{eq:dOmegaa} becomes $d\Omega_a=\theta\wedge\Omega_a$. Since
$a^{-2}g_a$ coincides with $g$ on $\V$ and with $a^{-1}g$ on $\D$, the first part follows from
the expression of the metric in Theorem~\ref{thm:A}.
Let $M$ be of type (ii) with $m>0$, and suppose that $d\Omega_a=\psi\wedge\Omega_a$ for some
$1$-form $\psi$. If we evaluate this equality on $B,X,JX$ and use \eqref{eq:dOmegaa}, we find
$\psi(B)=1$ for $X\in\ker H$ and $\psi(B)=a$ for $X\in\operatorname{im}H$, which is impossible
because $a\ne1$. Thus $(J,g_a)$ is not an LCAK structure.
Finally, let $M$ be of type (iv). In this case $d\Omega_a=(2-a)\,\theta\wedge\Omega_a$, so that
$(J,g_2)$ is almost K\"ahler. Its Lee form is zero and remains zero under
constant rescaling. For $a\ne2$, the Lee form $(2-a)\theta$ has unit length
for the unique normalization $g'=r^2g_a$ with $r=|2-a|/a$.
The corresponding  vector fields and forms satisfy
\[
 A'=\frac{A}{2-a},\qquad B'=\frac{B}{2-a},\qquad
 \alpha'=(2-a)\alpha,\qquad
 \Omega'|_\D=\frac{(2-a)^2}{a}\Omega|_\D .
\]
In particular,
\[
 [A',B']=-c'A',\qquad c'=-\frac{2}{2-a},\qquad
 d\alpha'|_\D=-\frac{a}{2-a}\,\Omega'|_\D .
\]
For $U,V\in\Gamma(\V)$ and $X\in\Gamma(\D)$, the Koszul formula and
$[U,V]\in\Gamma(\V)$ give
$g'(\nabla'_UV,X)=r^2a^2g(\nabla_UV,X)=0$.
Thus the leaves remain totally geodesic. The bracket of the orthonormal
fields $A',B'$ gives their sectional curvature $-c'^2\ne0$.
Suppose that $g'$ satisfies \eqref{eq:nullity} with parameters $\kappa'$ and $\mu'$. If
$\mu'=0$, then $R'(A',B')A'=0$, and the leaves would be flat. Hence $\mu'\ne0$, and
Theorem~\ref{thm:A} applies to $g'$. As $c'\ne0$, the structure is of type (iii) or (iv), so
that $d\alpha'|_\D$ is equal to $0$ or to $-\Omega'|_\D$. This gives $a=0$ or $a=1$, a
contradiction.
\end{proof}

\section{Complete manifolds of finite volume}\label{sec:global}

In this section we prove Theorem~\ref{thm:B}. We start with the case $\mu=0$. For $\mu\ne0$ we
first have to study the quotients of the warped metrics \eqref{eq:warpmetric}.

\subsection{The case \texorpdfstring{$\mu=0$}{mu=0}}
We need the following result, in which the nullity condition is not assumed. For compact
manifolds it is also a consequence of \cite[Theorem~17, \textup{(iii)}]{ADL2026}.

\begin{proposition}\label{prop:volpluri}
Let $M$ be a complete LCAK manifold of finite volume with unit parallel Lee form. Then $M$ is
pluricanonical.
\end{proposition}
\begin{proof}
By \eqref{eq:LBomega} and Proposition~\ref{prop:pluriselfcontained} we have to prove that the
form $\Phi=\Lie_B\Omega=\Omega-d\alpha-\alpha\wedge\theta$ is zero. We put
$\sigma=\Lie_B\alpha$. Since $\alpha=-\iota_B\Omega$, we have $\sigma=-\iota_B\Phi$, and in
particular $|\sigma|\le|\Phi|$.
As $B$ is a Killing vector field and $\Omega$ and $\alpha$ have constant length, we have
$\langle\Phi,\Omega\rangle=0$ and $\langle\sigma,\alpha\rangle=0$. Differentiating the first
equality along $B$ we get $\langle\Lie_B\Phi,\Omega\rangle=-|\Phi|^2$. On the other hand
$\Lie_B\Phi=\Phi-d\sigma-\sigma\wedge\theta$, where
$\langle\sigma\wedge\theta,\Omega\rangle=\langle\sigma,\alpha\rangle=0$. Therefore
\[
 \langle d\sigma,\Omega\rangle=|\Phi|^2 .
\]
We now integrate this identity. Let $\eta$ be a Lipschitz function with compact
support. Since $*\Omega$ is a constant multiple of $\Omega^n$,
\eqref{eq:setting} gives $d(*\Omega)=n\theta\wedge *\Omega$, and hence
$\delta\Omega=-n\iota_B\Omega=n\alpha$. This is orthogonal to $\sigma$.
Thus only the derivative of $\eta$ contributes in the integration by parts.
Using $|\iota_X\Omega|=|X|$ we obtain
\[
 \int_M\eta^2|\Phi|^2\,dV
   =-2\int_M\eta\,\langle\sigma,\iota_{\operatorname{grad}\eta}\Omega\rangle\,dV
   \le2\,\|\eta\Phi\|_{L^2}\|d\eta\|_{L^2} .
\]
Thus $\|\eta\Phi\|_{L^2}\le2\|d\eta\|_{L^2}$. Since $M$ is complete, for every $R>0$ we can
choose $\eta$ equal to $1$ on a ball of radius $R$, equal to $0$ outside the concentric ball of
radius $2R$, and with $|d\eta|\le2/R$. As $M$ has finite volume, $\|d\eta\|_{L^2}$ tends to
zero when $R\to\infty$, and hence $\Phi=0$.
\end{proof}

\begin{proof}[Proof of Theorem~\ref{thm:B}\textup{(ii)}]
Suppose that $\V$ is integrable. By Theorem~\ref{thm:completezero} we have
$\operatorname{div}B\ge0$, so the flow of $B$ does not decrease the volume for $t\ge0$. Since
it maps $M$ onto itself and the total volume is finite, it preserves the volume. Hence
$\operatorname{div}B=0$, and Theorem~\ref{thm:completezero} gives $S=0$, that is, $\theta$ is
parallel. If $\theta$ is parallel, then $M$ is pluricanonical by
Proposition~\ref{prop:volpluri}. Finally, if $M$ is pluricanonical, then $[A,B]=0$ by
\eqref{eq:pluribasic}, and $\V$ is integrable.
\end{proof}

\begin{remark}
Finite volume is necessary in Theorem~\ref{thm:B}\textup{(ii)}. The complete metric
$dt^2+ds^2+e^tg_N$ of Proposition~\ref{thm:warped}, with $c=0$ and $N$ complete, satisfies
\eqref{eq:nullity} with $\kappa=\mu=0$. In this case $\V$ is integrable, but the Lee form is
not parallel. Conversely, in the complete example of Theorem~\ref{td:thm:hyperbolic} the Lee
form is parallel, but $\V$ is not integrable.
\end{remark}

\subsection{Quotients of the warped metrics}
Let $M$ be a complete LCAK manifold which is locally of the form \eqref{eq:warpmetric}, with
$c\ne0$. The integrals of the Lee form along the closed curves define the homomorphism
\[
 \tau:\pi_1(M)\longrightarrow\R,\qquad \tau([\gamma])=\int_\gamma\theta ,
\]
whose values are called the periods of $\theta$. It is zero if and only if $\theta$ is exact.

\begin{theorem}\label{thm:periods}
Let $M$ be a complete connected LCAK manifold which is locally of the form
\eqref{eq:warpmetric}, with $c\ne0$, and suppose that $\theta$ is not exact. Then the universal
cover of $M$ is the global model \eqref{eq:warpmetric} on $\R\times\R\times\mathbb C^n$, where
$\mathbb C^n$ has the flat K\"ahler structure. The image of $\tau$ is infinite cyclic, and its
kernel is
\begin{enumerate}
\item trivial, or
\item isomorphic to $\mathbb Z^2$, and then $c=1/2$, or
\item isomorphic to $\mathbb Z^3$, and then $c=1$.
\end{enumerate}
All three cases occur.
\end{theorem}

\begin{proof}
\emph{Step 1.  }
On the universal cover $\widetilde M$ we can write $\theta=dt$ for a function $t$. The flow of
$B$ is complete and $B(t)=1$, so $\widetilde M$ is diffeomorphic to $\R\times\Sigma$, where
$\Sigma=t^{-1}(0)$ is connected and simply connected. Since $\Sigma$ is a closed hypersurface,
it is complete for the induced metric. By \eqref{eq:warpS} the restriction of $A$ to $\Sigma$
is a parallel vector field, and by the de Rham theorem $\Sigma$ is a Riemannian product
$\R\times N$, with $A=\partial_s$ on the first factor and $N$ complete and simply connected. As
in the proof of Proposition~\ref{thm:warped}, using the flow of $B$ we conclude that
$\widetilde M=\R\times\R\times N$ with the metric \eqref{eq:warpmetric}.
Let $\Gamma\cong\pi_1(M)$ be the group of deck transformations. Its elements preserve $J$, $g$
and $\theta$, and hence also $A$, $B$ and $\D$. Therefore they are of the form
\begin{equation}\label{eq:deck}
 (t,s,x)\longmapsto\bigl(t+T,\,e^{cT}s+a,\,F(x)\bigr),\qquad F^*g_N=e^{-T}g_N,\quad F^*J_N=J_N,
\end{equation}
where $T$ is the period of the corresponding element of $\pi_1(M)$. Since $\theta$ is not
exact, there is $\gamma\in\Gamma$ with $T>0$. Its component $F$ is a contraction of the complete
manifold $N$, so for every $x\in N$ the sequence $F^j(x)$ converges to a fixed point. As $F$
multiplies the distances by $\rho=e^{-T/2}<1$, the norms of the curvature tensor and of
$\nabla^NJ_N$ at $F^j(x)$ are $\rho^{-2j}$ and $\rho^{-j}$ times their values at $x$. They have
to be bounded, so both tensors vanish. Thus $N$ is flat and K\"ahler, that is,
$N=\mathbb C^n$. Choosing the origins of $\R$ and of $\mathbb C^n$ at the fixed points, we can
write
\begin{equation}\label{eq:gammanormal}
 \gamma(t,s,z)=(t+T,\,qs,\,\rho Uz),\qquad q=e^{cT},\quad \rho=e^{-T/2},\quad U\in U(n).
\end{equation}

\smallskip\noindent\emph{Step 2.  }
Let $\Gamma_0\subset\Gamma$ be the kernel of $\tau$. By \eqref{eq:deck} its elements have the
form
\[
 \delta(t,s,z)=(t,\,s+a_\delta,\,U_\delta z+b_\delta),\qquad U_\delta\in U(n).
\]
The homomorphism $\delta\mapsto a_\delta$ is injective. Indeed, let $a_\delta=0$. The
transformations $\gamma^j\delta\gamma^{-j}$, $j\ge0$, map the origin to $(0,0,\rho^jU^jb_\delta)$,
and these points converge to the origin. Since $\Gamma$ acts properly discontinuously, this is
possible only if $b_\delta=0$. Then $\delta$ has a fixed point, so it is the identity. In
particular $\Gamma_0$ is abelian.
Let $V_0\subset\mathbb C^n$ be the subspace of the vectors fixed by all the $U_\delta$. As
$\Gamma_0$ is normal, $V_0$ is invariant under $U$. We show that $b_\delta\in V_0$ for every
$\delta\in\Gamma_0$. The $U_\delta$ commute, so $V_0^\perp$ is the orthogonal sum of subspaces
on which they act by nontrivial characters $\chi$ of $\Gamma_0$. For the components of
$b_\delta$ in such a subspace, the commutativity of $\Gamma_0$ gives
\[
 (1-\chi(\delta_0))\,b_{\delta,\chi}=(1-\chi(\delta))\,b_{\delta_0,\chi}\qquad
 \text{for all }\delta,\delta_0\in\Gamma_0 .
\]
Choosing $\delta_0$ with $\chi(\delta_0)\ne1$, we see that $|b_{\delta,\chi}|$ is bounded by a
constant which does not depend on $\delta$. Hence the components of the vectors $b_\delta$ in
$V_0^\perp$ are uniformly bounded. But if we replace $\delta$ by $\gamma^{-j}\delta\gamma^j$, the
norm of this component is multiplied by $\rho^{-j}$, which tends to infinity. So it is zero.
It follows that $\delta\mapsto(a_\delta,b_\delta)$ is an injective homomorphism of $\Gamma_0$
into $\R\oplus V_0$. By proper discontinuity its image $\Lambda$ is discrete, and hence it is a
lattice in the real subspace $L$ that it generates.
Let $\eta\in\Gamma$ have period $T'$ and complex component
$z\mapsto\rho'U'z+b'$, where $\rho'=e^{-T'/2}$. For
$\delta'=\eta\delta\eta^{-1}\in\Gamma_0$ we have
\[
 U_{\delta'}=U'U_\delta(U')^{-1},\qquad
 b_{\delta'}=\rho'U'b_\delta+(I-U_{\delta'})b'.
\]
By normality, $U'$ preserves $V_0$. Thus both $b_{\delta'}$ and
$\rho'U'b_\delta$ lie in $V_0$, whereas $(I-U_{\delta'})b'$ is orthogonal
to $V_0$ and must vanish. Conjugation by $\eta$ therefore acts on
$\Lambda$ by the restriction of the linear map
\begin{equation}\label{eq:decklinear}
 (a,b)\longmapsto(e^{cT'}a,\;e^{-T'/2}U'b).
\end{equation}

\smallskip\noindent\emph{Step 3.  }
Suppose that $\Gamma_0$ is not trivial, and let $\Theta$ be the linear map
\eqref{eq:decklinear} corresponding to $\gamma$. It preserves the lattice $\Lambda$, so it is
not a contraction of $L$, and hence $c>0$ and $q>1$. If $(a,b)\in\Lambda$ is not zero, then
$a\ne0$ and $q^{-j}\Theta^j(a,b)$ converges to $(a,0)$. Therefore $L=\R\oplus L_0$ with
$L_0\subset V_0$. We put $k=\dim_{\R}L_0$. As $\Theta$ preserves a lattice of $L$, its
determinant is $\pm1$, that is, $q\rho^k=1$. By \eqref{eq:gammanormal} this means that
\[
 k=2c .
\]
We now prove that $k\le2$. The argument is similar to that of \cite[Lemma~3.5]{AO2018}, but here
$k$ may be odd. The characteristic polynomial of $\Theta$ on $L$ is monic with integer
coefficients. It has the simple root $q$, and all the other roots have modulus $\rho<1$. It is
irreducible over $\mathbb Q$, because the constant term of a monic integral factor without the
root $q$ would be a nonzero integer of modulus less than $1$. Hence its roots are distinct.
Suppose that there are two roots $\beta,\zeta\ne q$ with $\zeta\ne\beta,\bar\beta$. Then
$\beta\bar\beta=\rho^2=\zeta\bar\zeta$. We apply to this equality an automorphism of the
splitting field that maps $\beta$ to $q$. On the left-hand side we get a number of modulus $q^2$,
if $\beta$ is real, or $q\rho$, if it is not. On the right-hand side the images of $\zeta$ and
$\bar\zeta$ are different from $q$, so the modulus is $\rho^2$. This is a contradiction. Thus the
roots different from $q$ are either one real number or two complex conjugate numbers, and
$k=1$ or $k=2$. Since $\Gamma_0\cong\mathbb Z^{k+1}$ and $c=k/2$, we have case (ii) or case
(iii).

\smallskip\noindent\emph{Step 4.  }
The image of $\tau$ is a nonzero subgroup of $\R$, and we have to show that it is discrete. If
$\Gamma_0$ is not trivial, consider the elements of $\Gamma$ whose period $T'$ belongs to a
bounded interval. The restrictions to $L$ of the maps \eqref{eq:decklinear}
have uniformly bounded norm and preserve $\Lambda$. Each vector in a fixed
lattice basis therefore has only finitely many possible images in $\Lambda$.
There are only finitely many such restrictions, and so only finitely many
values of $e^{cT'}$ on the first coordinate of $L$. Since $c\ne0$, the
periods in the interval form a finite set. If $\Gamma_0$ is trivial, then $\Gamma$ is
abelian. The action of every element of $\Gamma$ on $\R\times\mathbb C^n$ commutes with that of
$\gamma$, and hence fixes the origin, which is the only fixed point of $\gamma$. So $\Gamma$ acts
on the line $\{(t,0,0)\}$ by the translations $t\mapsto t+T'$, and the periods form a discrete
set by proper discontinuity.

\smallskip\noindent\emph{Step 5.  }
For case (i) we take the cyclic group generated by a transformation \eqref{eq:gammanormal}. For
the other cases we add to it the translations of $\R\oplus\mathbb C^n$ by the elements of a
lattice $\Lambda$, contained in $\R\oplus\R$ or in $\R\oplus\mathbb C$, which is preserved by
$\gamma$. For case (ii) let $c=\frac12$, $q=\frac12(3+\sqrt5)$, $T=2\log q$ and $U=I$, so that
$\rho=q^{-1}$, and let $\Lambda$ be generated by $(1,1)$ and $(q,q^{-1})$. It is preserved by
$\gamma$ because $q^2=3q-1$. For case (iii) let $q>1$ and $\beta,\bar\beta$ be the roots of
$x^3-x-1$. We take $c=1$ and $T=\log q$, so that $\rho=q^{-1/2}=|\beta|$, and we choose $U$ in
such a way that $\rho U$ is the multiplication by $\beta$ on the first coordinate of
$\mathbb C^n$. The vectors
\[
 (1,1),\qquad(q,\beta),\qquad(q^2,\beta^2)
\]
of $\R\oplus\mathbb C$ are linearly independent over $\R$, because a real polynomial of degree at
most two cannot vanish at $q$, $\beta$ and $\bar\beta$ unless it is zero. The lattice $\Lambda$
that they generate is preserved by $\gamma$ because $q$ and $\beta$ are roots of $x^3-x-1$. In
both cases every group element is a lattice translation followed by a
power of $\gamma$. A compact set can meet its image for only finitely many
powers, by the change in $t$, and then for only finitely many lattice
translations. The action is free since a fixed point would force the power
and then the translation to be trivial.
\end{proof}

\begin{remark}
In Theorem~\ref{thm:periods} the manifold $M$ is LCK, because the fibre is flat. The rank of the
image of $\tau$ is the LCK rank of $M$, see \cite[Section~2.2]{OVrank}, and hence it is equal to
$1$. By contrast, a compact complex manifold $M$ which admits a Vaisman metric admits Vaisman
metrics of every LCK rank between $1$ and $b_1(M)$ \cite[Section~3.2]{OVrank}.
\end{remark}

\begin{corollary}
Let $M$ be a complete LCAK $(\kappa,\mu)$-space with $\mu\ne0$. If $M$ is an Einstein manifold
and its Lee form is not exact, then its universal cover is $\HH^{2n+2}(-1/4)$ and its
fundamental group is infinite cyclic.
\end{corollary}
\begin{proof}
By Corollary~\ref{cor:einstein}, $M$ is locally of the form \eqref{eq:warpmetric} with
$c=-1/2$. Hence in Theorem~\ref{thm:periods} the kernel of $\tau$ is trivial and $N$ is flat, so
that the sectional curvature is $-1/4$.
\end{proof}

\subsection{The case \texorpdfstring{$\mu\ne0$}{mu different from 0}}

\begin{proof}[Proof of Theorem~\ref{thm:B}\textup{(i)}]
By Table~\ref{tab:models} the divergence of $B$ is constant. The flow of $B$ is complete, and at
time $t$ it multiplies the volume by $e^{t\operatorname{div}B}$. As the volume of $M$ is finite,
$\operatorname{div}B=0$. By Table~\ref{tab:models} again, either $M$ is of type (i), and then it
is almost Vaisman, or it is of type (iii) with $c=\mu=n$. From now on we consider the second
case.
We first show that $\theta$ is not exact. If $\theta=df$, then $B(f)=1$, and the flow of $B$
maps the sets $\{j\le f<j+1\}$, $j\in\mathbb Z$, onto one another. Since it preserves the
volume, $M$ would contain infinitely many disjoint sets with the same positive volume, a
contradiction.
We can therefore apply Theorem~\ref{thm:periods}, and we use the notation of its proof. Let
$\gamma$ be an element whose period $T$ is the smallest positive one. Then $M$ is obtained from
the quotient of $[0,T]\times\R\times\mathbb C^n$ by $\Gamma_0$, identifying the two boundary
components by means of $\gamma$. For $c=n$ the volume element of \eqref{eq:warpmetric} is
$e^{(n-c)t}\,dt\,ds\,dz=dt\,ds\,dz$, where $dz$ is the Lebesgue measure of $\mathbb C^n$. Hence
the volume of $M$ is $T$ times that of the quotient of the Euclidean space
$\R\oplus\mathbb C^n$ by $\Gamma_0$. In particular $\Gamma_0$ is nontrivial.
The action on $L$ is by the translations of $\Lambda$, and on $L^\perp$ it
is orthogonal. If $D_\Lambda$ is a half-open fundamental parallelepiped in $L$,
then $D_\Lambda\times L^\perp$ is a fundamental domain for $\Gamma_0$.
Finite volume forces $L^\perp=0$, so $k=2n$. Since $k\le2$ and $c=n$,
we obtain $n=c=1$ and $(\kappa,\mu)=(1/2,1)$. The quotient of each slice
is a torus, and the identification of the two ends of the compact cylinder
shows that $M$ is compact.
It remains to recognize the Inoue surfaces. Since $L=\R\oplus\mathbb C$, the elements of
$\Gamma_0$ are translations. We choose the origins in the $s$- and
$z$-coordinates at the fixed points of the affine maps associated with
the chosen element $\gamma$ of least positive period, as in \eqref{eq:gammanormal}. For $c=1$ the
functions $w=-s+ie^t$ and $z\in\mathbb C$ are holomorphic coordinates on
the product of the upper half-plane and $\mathbb C$. In these coordinates the metric is
\[
 g=\frac{|dw|^2}{(\operatorname{Im}w)^2}+(\operatorname{Im}w)\,|dz|^2 ,
\]
and $\Gamma$ is generated by the translations of the lattice and by
\[
 \gamma(w,z)=(qw,\beta z),\qquad q=e^T,\quad q|\beta|^2=1 .
\]
By Step~3 of the proof of Theorem~\ref{thm:periods}, $\beta$ is nonreal.
Let $(a_i,b_i)$, $1\le i\le3$, be a basis of the translation lattice in the
$(w,z)$ coordinates. Then
\[
 (qa_i,\beta b_i)=\sum_{j=1}^3 m_{ij}(a_j,b_j),\qquad
 (m_{ij})\in SL(3,\mathbb Z),
\]
since the real determinant is $q|\beta|^2=1$. Thus $(a_i)$ and $(b_i)$
are eigenvectors for $q$ and $\beta$, respectively. These are precisely
the data defining an Inoue surface of type $S^0$ with the Tricerri metric
\cite{Inoue1974,Tricerri1982}. Conversely, the transformations that define
any Inoue surface of type $S^0$ preserve $g$, $J$ and $\theta$, and by
Proposition~\ref{thm:warped} the induced structure satisfies \eqref{eq:nullity} with
$(\kappa,\mu)=(1/2,1)$.
\end{proof}

\begin{corollary}
Let $M$ be a complete LCK manifold of finite volume satisfying \eqref{eq:nullity}, with $\kappa$
and $\mu$ arbitrary. Then either $M$ is Vaisman, or it is one of the Inoue surfaces in
Theorem~\ref{thm:B}. In particular the Lee form is harmonic, and $M$ is Vaisman if
$\dim M\ge6$.
\end{corollary}
\begin{proof}
By Theorem~\ref{thm:LCK_classification} the distribution $\V$ is integrable, also for $\mu=0$.
Hence by Theorem~\ref{thm:B} either $M$ is almost Vaisman, and then it is Vaisman because $J$ is
integrable, or it is one of the Inoue surfaces. In both cases $\operatorname{div}B=0$, so the
closed form $\theta$ is also coclosed.
\end{proof}

\section{Final remarks}\label{sec:final}
We end with three questions.

The first one concerns the case $\mu=0$. By Theorem~\ref{thm:B}\textup{(ii)}, on a complete
LCAK $(\kappa,0)$-space of finite volume the distribution $\V$ is integrable if and only if the
structure is almost Vaisman, while the example in Theorem~\ref{td:thm:hyperbolic}, where $\V$ is
not integrable, has infinite volume. \emph{Is $\V$ integrable on every complete LCAK
$(\kappa,0)$-space of finite volume?}

The second question concerns the part of \eqref{eq:nullity} obtained by
setting $Y=A$. Equivalently, we prescribe the Jacobi operator on $A^\perp$ by
\[
 R(X,A)A=\kappa\PP X+\mu hX\qquad (X\perp A).
\]
By Remark~\ref{rem:sharp}, this condition allows a nonparallel Lee form
even on compact pluricanonical manifolds.
\emph{Which compact LCAK manifolds with unit Lee form satisfy this equation
for some constants $\kappa$ and $\mu$?}

Finally, one can allow $\kappa$ and $\mu$ in \eqref{eq:nullity} to be smooth
functions. For non-Sasakian contact metric manifolds of dimension greater
than three, both functions must be constant \cite[Theorem~3.5]{KT2000}.
In the LCAK setting there are examples with nonconstant parameters in every
even dimension at least four. Indeed, let $(N,J_N,g_N)$ be almost K\"ahler
and let $f$ be a positive smooth function on an interval, with $f'\ne0$
everywhere. Then
\[
 g=dt^2+f^2ds^2+e^tg_N,\qquad A=f^{-1}\partial_s,\qquad J|_{TN}=J_N,
\]
with $J\partial_t=A$, defines an LCAK structure with Lee form $dt$ satisfying
\eqref{eq:nullity} with
\[
 \kappa=-\frac{f'}{2f},\qquad \mu=-\frac{f''}{f'} .
\]
For $f=e^{-ct}$ with $c\ne0$ this is the metric \eqref{eq:warpmetric}.
\emph{Is there a local classification analogous to Theorem~\ref{thm:A}
when $\kappa$ and $\mu$ are smooth functions?}

\end{document}